\documentclass[11pt,a4paper]{article}
\usepackage[margin=23mm]{geometry}
\usepackage{amsmath,amssymb,amsthm}
\usepackage[T1]{fontenc}
\usepackage{lmodern}
\usepackage{microtype}
\usepackage{enumitem}
\setlist{topsep=4pt plus 1pt,itemsep=1.5pt,parsep=1pt,listparindent=\parindent}
\usepackage[hidelinks]{hyperref}
\hypersetup{
  pdftitle={Finite-band operators between Musielak--Orlicz sequence spaces: compactness and essential norms},
  pdfauthor={Martin Pavlov and Boyan Zlatanov}
}

\allowdisplaybreaks[1]
\newtheorem{theorem}{Theorem}[section]
\newtheorem{lemma}[theorem]{Lemma}

\newtheorem{corollary}[theorem]{Corollary}
\newtheorem{proposition}[theorem]{Proposition}
\theoremstyle{definition}
\newtheorem{definition}[theorem]{Definition}
\newtheorem{remark}[theorem]{Remark}
\newtheorem{example}[theorem]{Example}
\newtheorem{counterexample}[theorem]{Counterexample}

\newlength{\bodyparindent}
\numberwithin{equation}{section}
\renewcommand{\labelenumi}{\textnormal{(\roman{enumi})}}
\renewcommand{\labelenumii}{\textnormal{(\roman{enumii})}}

\newcommand{\R}{\mathbb R}
\newcommand{\N}{\mathbb N}
\newcommand{\essnorm}[1]{\lVert #1\rVert_{\mathrm e}}
\newcommand{\supp}{\operatorname{supp}}
\newcommand{\dist}{\operatorname{dist}}

\title{Finite-band operators between Musielak--Orlicz\\
  sequence spaces: compactness and essential norms}
\author{Martin Pavlov\thanks{ORCID \href{https://orcid.org/0009-0009-6294-5660}{0009-0009-6294-5660}.} \qquad Boyan Zlatanov\thanks{Corresponding author.
  ORCID \href{https://orcid.org/0000-0002-5857-9372}{0000-0002-5857-9372}.}\\[0.6em]
  \small Faculty of Mathematics and Informatics, University of Plovdiv Paisii Hilendarski\\
  \small 24~Tsar Assen Str., 4000 Plovdiv, Bulgaria\\
  \small \href{mailto:mpavlov@uni-plovdiv.bg}{mpavlov@uni-plovdiv.bg}\qquad
  \href{mailto:bobbyz@uni-plovdiv.bg}{bobbyz@uni-plovdiv.bg}}
\date{}

\begin{document}
\maketitle

\begin{abstract}
We characterize boundedness and compactness of finite-band matrices between real Musielak--Orlicz sequence spaces. A finite average of periodic sign changes extracts each diagonal on the whole domain. Reindexing then identifies the diagonal with a pointwise multiplier. Compactness is equivalent to convergence of all multiplier tail norms to zero, without any doubling assumption. If \(L\) is the limit of the output tail norms of a bounded finite-band matrix, its essential norm lies between \(L/2\) and \(L\). Both constants are sharp, and equality with \(L\) holds for a reflexive domain or a target satisfying the doubling condition \(\delta_2\). For a weighted supremum domain, compactness amounts to membership of the scaled diagonals in the Musielak--Orlicz heart. In the reverse direction, row norms determine boundedness and compactness. We construct a weighted shift of essential norm one on a variable-exponent space for which the images of the normalized coordinate vectors tend to zero in norm.
\end{abstract}

\section{Introduction}\label{sec:intro}

A matrix \(A=(a_{nk})_{n,k\ge1}\) has finite bandwidth if there are nonnegative integers \(r,s\) such that \(a_{nk}=0\) whenever \(k-n\notin\{-r,\ldots,s\}\). Each output coordinate then depends on at most \(r+s+1\) neighbouring input coordinates. Diagonal, bidiagonal and tridiagonal matrices are familiar examples from difference equations and discretizations of differential operators. For their spectral analysis, see, for instance, the spectral inclusion sets of Chandler-Wilde, Chonchaiya and Lindner~\cite{ChandlerWildeChonchaiyaLindner2023}. We study boundedness, compactness and the essential norm, i.e., the distance in operator norm to the compact operators between the same spaces.

The classical sequence spaces \(\ell_p\), \(1\le p<\infty\), provide a starting point for such problems. The multiplication operator \(M_dx=(d_nx_n)_n\) on \(\ell_p\) is bounded if and only if \(d\in\ell_\infty\) and compact if and only if \(d\in c_0\)~\cite{Castillo2025}. For \(d\in\ell_\infty\), Voigt's formula~\cite{Voigt2022} applied to counting measure on \(\mathbb N\) gives \(\essnorm{M_d}=\limsup_{n\to\infty}|d_n|\).

For a finite-band matrix on \(\ell_p\), boundedness is equivalent to boundedness of each diagonal sequence, and compactness to convergence of each diagonal sequence to zero. These are the classical band-operator criteria on the half-line, obtained by extending the matrix by zero to \(\mathbb Z\)~\cite{Hagger2016,Seidel2022}.

For multipliers between two power sequence spaces, the criteria depend on the direction of the mapping. If \(1\le p\le q<\infty\), then \(M_d:\ell_p\to\ell_q\) is bounded if and only if \(d\in\ell_\infty\) and compact if and only if \(d\in c_0\). In the reverse direction, for \(1\le p<q<\infty\), boundedness and compactness of \(M_d:\ell_q\to\ell_p\) are both equivalent to \(d\in\ell_{r_{p,q}}\), where \(1/r_{p,q}=1/p-1/q\). Both cases follow from the descriptions of the multiplier spaces and the compactness criterion in~\cite{KiwerskiTomaszewski}. In the latter range, Pitt's theorem gives the stronger conclusion that every bounded linear operator from \(\ell_q\) to \(\ell_p\) is compact~\cite{Delpech2009}.

Introducing weights changes the relative norms of the coordinates, even when the underlying power is constant. Caicedo, Ramos-Fern\'andez and Salas-Brown~\cite{Caicedo2023} characterized bounded and compact tridiagonal operators on a weighted \(\ell_2\) space and obtained two-sided estimates for their essential norms. Castillo, Chaparro and Chaparro~\cite{Castillo2025} investigated multiplication operators on weighted Lebesgue sequence spaces, including their compactness and essential norms. A related approach is to consider weighted composition operators, whose coordinates have the form \((W_{u,\sigma}x)_n=u_nx_{\sigma(n)}\), where \(\sigma\) maps the positive integers into themselves. A weighted shift is obtained by taking a fixed displacement wherever the shifted index is positive and zero coefficients at the remaining indices. Carpintero, Ramos-Fern\'andez and Sanabria~\cite{Carpintero2022} gave boundedness and compactness criteria for weighted composition operators between weighted supremum spaces. Cardona-Gutierrez, Ramos-Fern\'andez and Vacca-Gonz\'alez~\cite{Cardona2025} studied differences of two such operators between weighted \(\ell_p\) spaces with the same exponent, obtaining boundedness and compactness tests involving normalized coordinate vectors and essential-norm formulas for single weighted composition operators. Differences of two weighted shifts with distinct fixed displacements are particular matrices supported on two diagonals.

Let \(\ell_\varphi\) denote the Orlicz sequence space generated by an Orlicz function \(\varphi\)~\cite[p.~137]{LindenstraussTzafriri1977}. Djakov and Ramanujan~\cite{DjakovRamanujan2000} described the space of multipliers between two Orlicz sequence spaces in terms of a third Orlicz function. For bounded multiplication operators on \(\ell_\varphi\), Ramos-Fern\'andez and Salas-Brown~\cite{RamosSalas2020} obtained the same essential-norm formula as on \(\ell_p\), namely \(\essnorm{M_d}=\limsup_n|d_n|\).

Following~\cite{Zlatanov2013}, we write \(\ell_\varphi(\omega)\) for the weighted Orlicz sequence space generated by the Orlicz function \(\varphi\) and a positive weight sequence \(\omega=(\omega_n)_{n\ge1}\). Ramos-Fern\'andez, Ramos-Salas and Salas-Brown~\cite{Ramos2025} studied boundedness, compactness and essential norms of tridiagonal operators between weighted Orlicz and weighted \(\ell_\infty\) spaces. For weights acting inside the Orlicz function, their criteria involve the three diagonal sequences and ratios of consecutive weights such as \(\omega_{n+1}/\omega_n\). They also studied tridiagonal operators acting on a single weighted Orlicz space under additional assumptions on the weight.

Both \(\ell_\varphi\) and \(\ell_\varphi(\omega)\) are special cases of the Musielak--Orlicz sequence space \(\ell_\Phi\) generated by a Musielak--Orlicz function \(\Phi=(\varphi_n)_{n\ge1}\)~\cite[pp.~33--42]{Musielak1983} (see also~\cite{HudzikYe1990}). Le\'snik and Tomaszewski~\cite{LesnikTomaszewski2021} characterized the pointwise multiplier space between two Musielak--Orlicz spaces in terms of an appropriate generalization of the Legendre transform of their generating functions. Ramos-Fern\'andez, Rivera-Sarmiento and Salas-Brown~\cite{Rivera2024} established the essential-norm formula for diagonal self-maps of K\"othe sequence spaces under order-continuity and basis assumptions. For multipliers between distinct K\"othe sequence spaces with the Fatou property, Kiwerski and Tomaszewski~\cite{KiwerskiTomaszewski,KiwerskiTomaszewski} related the essential norm to the limiting multiplier tail norms under reflexivity of the domain or separability of the target. Quevedo-Enciso, Ramos-Fern\'andez and Salas-Brown~\cite{Quevedo2026} characterized compactness of bounded pointwise continuous self-maps of K\"othe sequence spaces with the Fatou property using norm-bounded sequences converging coordinatewise to zero. This last result is not restricted to finite-band matrices.

Consider the finite-band matrix with coefficients \(t_n^{(j)}=a_{n,n+j}\) for \(n+j\ge1\). In the mapping from \(\ell_\Phi\) to \(\ell_\Psi\), the input \(x_{n+j}\) is measured by \(\varphi_{n+j}\) and its contribution \(t_n^{(j)}x_{n+j}\) to the output by \(\psi_n\). Even for a self-map, these two functions may differ. In a variable-exponent space the first upper diagonal, for instance, couples the powers \(p_{n+1}\) and \(p_n\). Which conditions on these pairs of functions and on the coefficients characterize boundedness and compactness?

Two features of the problem rule out a direct application of the argument for \(\ell_p\). An unweighted shift can be unbounded when adjacent coordinates have different growth laws or weights. Also, finitely supported sequences need not be dense, so an identity verified only on these sequences may fail on the full domain. We extract each diagonal from the matrix by averaging periodic changes of signs. The average is finite and acts coordinatewise on every input. Reindexing the extracted diagonal then gives a multiplier between two specified sequence spaces.

Theorem~\ref{thm:mo-band} characterizes boundedness by membership in the corresponding multiplier spaces and compactness by convergence of the multiplier tail norms to zero. Neither characterization requires doubling. When the target satisfies \(\delta_2\), the limiting tail norms give the essential norms of the individual diagonals. Their maximum and sum bound the essential norm of the matrix. More generally, Proposition~\ref{prop:comparison-tails} gives sharp bounds in terms of the limit \(L(F)\) of the output tail norms. The essential norm can be as small as \(L(F)/2\) even for a single multiplier between Musielak--Orlicz sequence spaces. This distinction between compactness and exact essential norms is relevant to the question raised in~\cite{KiwerskiTomaszewski}.

Corollary~\ref{cor:external-multiplier} gives finite-support modular tests for operators between weighted Orlicz spaces with independent weights and generators. Theorem~\ref{thm:supremum} treats both directions between \(\ell_\Phi\) and a weighted supremum space \(\ell_\infty(v)\). For a finite-band matrix from \(\ell_\infty(v)\) to \(\ell_\Phi\), the scaled diagonals must belong to \(\ell_\Phi\) for boundedness and to its heart \(h_\Phi\) for compactness. These conditions are also sufficient. In the reverse direction we give row criteria and sharp essential-norm estimates. The results extend several tridiagonal criteria in~\cite{Ramos2025}. For variable powers, even uniform doubling does not justify a compactness test on normalized coordinate vectors alone. Counterexample~\ref{cex:noncompact} exhibits a shift \(T\) of essential norm one for which \(\|T\widehat e_n\|_\Phi\to0\).

Section~\ref{sec:prelim} introduces the spaces, matrices and multiplier norms. We state the main results in Section~\ref{sec:main} and prove them in Section~\ref{sec:auxiliary}. Section~\ref{sec:consequences} treats tridiagonal matrices, weighted supremum spaces and alternating powers. Section~\ref{sec:related} compares the results with earlier work and proves the sharp estimates for \(L(F)\). Examples and conclusions follow in Sections~\ref{sec:examples} and~\ref{sec:conclusions}.

\section{Preliminaries}\label{sec:prelim}

All spaces and operators are real. We write \(\N=\{1,2,\ldots\}\), \(\R\) for the real field and \(\ell^0=\R^{\N}\) for the space of all real sequences with coordinatewise operations. For a normed space \(X\), let \(B_X=\{x\in X:\|x\|_X\le1\}\) and let \(X^*\) denote its continuous dual with norm \(\|f\|_{X^*}=\sup_{x\in B_X}|f(x)|\). Subscripts on norms are omitted when the space is clear.

We use \(\to\) for norm convergence and \(\rightharpoonup\) for weak convergence, unless another mode of convergence is specified. Coordinatewise convergence of \(z^{(m)}\) to \(z\) means that \(z_k^{(m)}\to z_k\) for every fixed \(k\). The arrows \(\uparrow\) and \(\downarrow\) indicate monotone convergence, coordinatewise for sequences of vectors.

\subsection{Musielak--Orlicz sequence spaces}\label{sec:mo-prelim}

For background on Orlicz and Musielak--Orlicz sequence spaces, see~\cite[p.~137]{LindenstraussTzafriri1977}, \cite[pp.~33--42]{Musielak1983} and~\cite{HudzikYe1990}. In this paper an Orlicz function is a finite, continuous, even, convex function \(\varphi:\R\to[0,\infty)\) with \(\varphi(0)=0\) and \(\varphi(t)>0\) for \(t\ne0\). We extend functions specified on \([0,\infty)\) evenly to \(\R\). Convexity gives \(\varphi(s)\le(s/t)\varphi(t)\) for \(0<s<t\). Hence \(\varphi\) is strictly increasing and unbounded on \([0,\infty)\), where we denote its inverse by \(\varphi^{-1}\).

An \(N\)-function additionally satisfies \(\lim_{t\downarrow0}\varphi(t)/t=0\) and \(\lim_{t\to\infty}\varphi(t)/t=\infty\). Thus \(|t|^p\) is an Orlicz function for \(1\le p<\infty\) and an \(N\)-function for \(1<p<\infty\). The complementary function is \(\varphi^*(u)=\sup_{t\ge0}(|u|t-\varphi(t))\), possibly taking the value \(+\infty\). For \(\varphi(t)=|t|^p\) and \(p>1\), maximization gives \(\varphi^*(u)=(p-1)p^{-p'}|u|^{p'}\), where \(p'=p/(p-1)\).

A Musielak--Orlicz function is a sequence \(\Phi=(\varphi_n)_n\) of Orlicz functions. Throughout this paper, \(\Phi\) always denotes this sequence, and \(\varphi_n\) denotes its \(n\)-th component. For \(x\in\ell^0\), define the associated modular by \(\widetilde{\Phi}(x)=\sum_{n=1}^{\infty}\varphi_n(x_n)\).
The Musielak--Orlicz sequence space generated by \(\Phi\) is \(\ell_\Phi=\{x\in\ell^0:\widetilde{\Phi}(\lambda x)<\infty\text{ for some }\lambda>0\}\)
endowed with the Luxemburg norm \(\|x\|_\Phi=\inf\{\lambda>0:\widetilde{\Phi}(x/\lambda)\le1\}\).

The corresponding heart is \(h_\Phi=\{x\in\ell^0:\widetilde{\Phi}(\lambda x)<\infty\text{ for every }\lambda>0\}\).

For \(x\in\ell^0\), its support is \(\supp x=\{n\in\N:x_n\ne0\}\), and for \(A\subseteq\N\), \(\mathbf 1_A\) denotes its indicator sequence. We write \(c_{00}\) for the finitely supported sequences, \((e_n)\) for the canonical unit vectors, and \(P_Nx=\sum_{n=1}^Nx_ne_n\), \(Q_N=I-P_N\), \(P_0=0\), and \(Q_0=I\), where \(I\) is the identity operator.

\begin{proposition}[{\cite[p.~53]{HarjulehtoHasto2019}}]\label{prop:unit-ball}
Let \(\Phi=(\varphi_n)_n\) be a Musielak--Orlicz function.
\begin{enumerate}
\item For every \(x\in\ell_\Phi\) and \(C>0\), \(\|x\|_\Phi\le C\) if and only if \(\widetilde{\Phi}(x/C)\le1\).
\item The closed unit ball is \(B_{\ell_\Phi}=\{x\in\ell_\Phi:\widetilde{\Phi}(x)\le1\}\).
\end{enumerate}
\end{proposition}

A weight is a sequence \(\omega=(\omega_n)_{n\ge1}\) of positive real numbers. Following~\cite{Zlatanov2013}, we put \(\Phi^\omega=(\omega_n\varphi)_n\) and \(\ell_\varphi(\omega)=\ell_{\Phi^\omega}\).
For \(\omega_n=1\), we write \(\ell_\varphi\), \(h_\varphi\) and \(\|\cdot\|_\varphi\).

For \(\varphi(t)=|t|^p\), \(1\le p<\infty\), this yields \(\ell_p(\omega)\) with norm \(\|x\|_{p,\omega}=(\sum_n\omega_n|x_n|^p)^{1/p}\), and \(\ell_p\) for the constant weight one.

For a weight \(v\), the weighted supremum space is \(\ell_\infty(v)=\{x\in\ell^0:\sup_n v_n|x_n|<\infty\}\) with norm \(\|x\|_{\infty,v}=\sup_n v_n|x_n|\)~\cite{Ramos2025}.
Its closed subspace \(c_0(v)=\left\{x\in\ell^0:\lim_{n\to\infty}v_nx_n=0\right\}\)
is equipped with the same norm. For \(v_n=1\), we obtain \(\ell_\infty\) and \(c_0=\{x\in\ell^0:\lim_{n\to\infty}x_n=0\}\), both with the supremum norm \(\|x\|_\infty=\sup_n|x_n|\).

\begin{definition}[{\cite{Zlatanov2013}}]\label{def:kothe}
A K\"othe sequence space is a Banach space \(X\subseteq\ell^0\) satisfying the following two conditions.
\begin{enumerate}
\item If \(x\in X\), \(z\in\ell^0\) and \(|z_n|\le|x_n|\) for every \(n\), then \(z\in X\) and \(\|z\|_X\le\|x\|_X\).
\item There exists \(u\in X\) such that \(u_n>0\) for every \(n\).
\end{enumerate}
\end{definition}

The first property is called the ideal property. Together, the two properties ensure that every canonical unit vector belongs to \(X\), and hence \(c_{00}\subseteq X\). The same definition applies to sequences indexed by a subset of \(\N\). The spaces \(\ell_\Phi\), \(\ell_\varphi(\omega)\), \(\ell_\infty(v)\) and \(c_0(v)\) are K\"othe sequence spaces. Multiplication by an arbitrary sequence of signs is an isometry. Coordinate evaluations are continuous, since \(|x_n|\,\|e_n\|_X\le\|x\|_X\), and the projections \(P_N\) and \(Q_N\) are contractions.

The associate space \(X'\) consists of the sequences \(y\) for which \(\|y\|_{X'}=\sup_{x\in B_X}\sum_n|x_ny_n|<\infty\). The pairing \(x\mapsto\sum_nx_ny_n\) embeds \(X'\) isometrically into \(X^*\), by the freedom to change signs. The norm on \(X\) is order continuous if \(0\le x^{(m)}\downarrow0\) coordinatewise in \(X\) implies \(\|x^{(m)}\|_X\to0\).

An Orlicz function \(\varphi\) is called normalized if \(\varphi(1)=1\). A Musielak--Orlicz function \(\Phi=(\varphi_n)_n\) is called normalized if each \(\varphi_n\) is normalized, that is, \(\varphi_n(1)=1\) for every \(n\in\N\).

For \(\ell_\Phi\) we write \(s_n=\varphi_n^{-1}(1)\), \(\delta_n=1/s_n=\|e_n\|_\Phi\) and \(\widehat e_n=e_n/\delta_n\).

Then \(\|\widehat e_n\|_\Phi=1\), and the ideal property gives the coordinate bound \(|x_n|\delta_n\le\|x\|_\Phi\) for \(x\in\ell_\Phi\).

Set \(Ux=(\delta_nx_n)_n\), \(\widehat\varphi_n(t)=\varphi_n(s_nt)=\varphi_n(t/\delta_n)\) and \(\widehat\Phi=(\widehat\varphi_n)_n\). Then \(U\) identifies \(\ell_\Phi\) isometrically with \(\ell_{\widehat\Phi}\), and \(\widehat\varphi_n(1)=1\) for every \(n\). If \(\Phi\) is normalized, then \(s_n=\delta_n=1\), \(\widehat e_n=e_n\) and \(U=I\). For this weight \(\delta\), \(c_0(\delta)=\{x\in\ell^0:\delta_nx_n\to0\}\) with norm \(\|x\|_{\infty,\delta}=\sup_{n\ge1}\delta_n|x_n|\).

We say that \(\varphi\) satisfies \(\Delta_2(0)\) if there exist \(C,t_0>0\) such that \(\varphi(2t)\le C\varphi(t)\) for \(0\le t\le t_0\). If the inequality holds with a single constant \(C\) for all \(t\ge0\), we call it the global \(\Delta_2\) condition. For a family of functions, uniform global doubling means that one constant works for every member.

\begin{definition}[{\cite{HudzikYe1990}}]\label{def:delta-sequence}
We say that \(\Phi\in\delta_2\) if there exist \(K,\eta>0\) and a nonnegative sequence \((\varepsilon_n)\in\ell_1\) such that \(\varphi_n(2t)\le K\varphi_n(t)+\varepsilon_n\) whenever \(n\in\N\), \(t\ge0\) and \(\varphi_n(t)\le\eta\).
\end{definition}

Hudzik and Ye~\cite{HudzikYe1990} use the notation \(\delta_2^0\) and allow finitely many exceptional indices. If the inequality in Definition~\ref{def:delta-sequence} is initially assumed only for \(n\ge n_0\), with \(\sum_{n\ge n_0}\varepsilon_n<\infty\), put \(\varepsilon_n=\varphi_n\bigl(2\varphi_n^{-1}(\eta)\bigr)\) for \(1\le n<n_0\). This extends the inequality to all coordinates while keeping the errors summable.

Substitution of \(s_nt\) for \(t\) shows that \(\Phi\in\delta_2\) if and only if \(\widehat\Phi\in\delta_2\), with the same constants and errors. If \(\varphi\) satisfies global \(\Delta_2\), then \(\Phi^\omega\in\delta_2\) with zero errors for every weight. If \(\inf_n\omega_n=w>0\), then \(\Delta_2(0)\) suffices, since \(\omega_n\varphi(t)\le w\varphi(t_0)\) implies \(|t|\le t_0\).

\begin{definition}[{\cite[pp.~1--2]{LindenstraussTzafriri1977}}]\label{def:schauder}
A sequence \((u_n)_{n\ge1}\) in a Banach space \(X\) is a Schauder basis of \(X\) if for every \(x\in X\) there is a unique sequence of scalars \((a_n)_{n\ge1}\) such that \({\lim_{N\to\infty}\left\|x-\sum_{n=1}^N a_nu_n\right\|_X=0}\).
We write \(u_n^*(x)=a_n\) for the corresponding coefficient functionals \(u_n^*\in X^*\).
\end{definition}

\begin{definition}[{\cite[pp.~15, 18]{LindenstraussTzafriri1977}}]\label{def:unconditional}
A Schauder basis \((u_n)_{n\ge1}\) of \(X\) is unconditional if for every \(x\in X\) and every permutation \(\pi\) of \(\N\), \({\lim_{N\to\infty}\left\|x-\sum_{k=1}^N u_{\pi(k)}^*(x)u_{\pi(k)}\right\|_X=0}\).
\end{definition}

\begin{definition}[{\cite[p.~8]{LindenstraussTzafriri1977}}]\label{def:shrinking}
A Schauder basis \((u_n)_{n\ge1}\) of \(X\) is shrinking if its coefficient functionals \((u_n^*)_{n\ge1}\) form a Schauder basis of \(X^*\), that is, for every \(f\in X^*\), \({\lim_{N\to\infty}\left\|f-\sum_{n=1}^N f(u_n)u_n^*\right\|_{X^*}=0}\).
Equivalently, if \(X_N=\overline{\operatorname{span}}\{u_n:n>N\}\), then \(\lim_{N\to\infty}\|f|_{X_N}\|_{X_N^*}=0\) for every \(f\in X^*\).
\end{definition}

\begin{proposition}[{\cite{HudzikYe1990}}]\label{thm:heart}
Let \(\Phi=(\varphi_n)_n\) be a Musielak--Orlicz function.
\begin{enumerate}
\item \(h_\Phi=\overline{c_{00}}^{\|\cdot\|_\Phi}=\{x\in\ell_\Phi:\lim_{N\to\infty}\|Q_Nx\|_\Phi=0\}\).
\item If \(\Phi\in\delta_2\), then \(\ell_\Phi=h_\Phi\). Consequently, \(c_{00}\) is dense in \(\ell_\Phi\), and the canonical unit vectors form an unconditional Schauder basis.
\end{enumerate}
\end{proposition}

For weighted Orlicz spaces the coordinate normalization in~\cite{Ramos2025} is \(\delta_n=1/\varphi^{-1}(1/\omega_n)\). The next corollary gives the inclusion in \(c_0(\delta)\) that holds for the heart of every Musielak--Orlicz space.

\begin{corollary}\label{cor:heart-c0}
Let \(\Phi=(\varphi_n)_n\) be a Musielak--Orlicz function and let \(\delta_n=\|e_n\|_\Phi\) for each \(n\in\N\).
The inclusion \(h_\Phi\subseteq c_0(\delta)\) is contractive. More precisely, \({\|x\|_{\infty,\delta}\le\|x\|_\Phi}\) for every \(x\in h_\Phi\).
In particular, if \(\Phi\in\delta_2\), then \(\ell_\Phi\subseteq c_0(\delta)\) and \({\|x\|_{\infty,\delta}\le\|x\|_\Phi}\) for every \(x\in\ell_\Phi\).
\end{corollary}

\begin{proof}
Let \(x\in h_\Phi\). By the ideal property, \(|x_n|\delta_n=\|x_ne_n\|_\Phi\le\|Q_{n-1}x\|_\Phi\). Proposition~\ref{thm:heart}~\textnormal{(i)} gives \(\lim_{n\to\infty}\|Q_{n-1}x\|_\Phi=0\), hence \(\lim_{n\to\infty}\delta_nx_n=0\). Thus \(x\in c_0(\delta)\), and taking the supremum over \(n\) yields the stated norm estimate. If \(\Phi\in\delta_2\), Proposition~\ref{thm:heart}~\textnormal{(ii)} gives \(\ell_\Phi=h_\Phi\), so the same conclusion holds for every \(x\in\ell_\Phi\).
\end{proof}

The inclusion for the whole space stated just before~\cite{Ramos2025} needs an additional hypothesis. Indeed, take \(\varphi(t)=e^{t^2}-1\), \(\omega_n=2^{-n}\) and \(x_n=\sqrt{\log(1+2^n)}\). Then \(\delta_n x_n=1\) for every \(n\), yet
\[
\widetilde{\Phi^\omega}(x/2)
=\sum_{n\ge1}2^{-n}\bigl((1+2^n)^{1/4}-1\bigr)
\le 2^{1/4}\sum_{n\ge1}2^{-3n/4}<\infty.
\]

\noindent\hspace*{\bodyparindent}Thus \(x\in\ell_\varphi(\omega)\setminus c_0(\delta)\), even though \(\omega_n/\omega_{n+1}=2\) and \(\varphi\) satisfies \(\Delta_2(0)\) by Example~\ref{ex:three-diagonals}. In fact \(\widetilde{\Phi^\omega}(x)=\infty\), so \(x\notin h_{\Phi^\omega}\). Example~\ref{ex:no-delta2} gives a related failure with varying powers.

\subsection{Band matrices and their diagonals}\label{sec:band}

For K\"othe sequence spaces \(X,Y\), a real matrix \(A=(a_{ik})_{i,k\ge1}\) defines a linear operator \(F_A:X\to Y\) if for every \(x\in X\) the series \((F_Ax)_i=\sum_{k=1}^\infty a_{ik}x_k\) converges for each \(i\) and the resulting sequence belongs to \(Y\).

For an integer \(j\), let \(D_j=(d_{ik}^{(j)})_{i,k\ge1}\), where \(d_{ik}^{(j)}=a_{ik}\) if \(k-i=j\) and \(d_{ik}^{(j)}=0\) otherwise. Thus \(D_0\) is the main diagonal, and positive and negative \(j\) correspond to upper and lower diagonals, respectively. The associated operator satisfies \((D_jx)_i=a_{i,i+j}x_{i+j}\) for \(i+j\ge1\) and \((D_jx)_i=0\) otherwise.

\begin{definition}[{\cite{ChandlerWildeChonchaiyaLindner2023}}]\label{def:finite-band}
An infinite matrix \(A=(a_{ik})_{i,k\ge1}\) is called a finite-band matrix if there exist nonnegative integers \(r\) and \(s\) such that \(a_{ik}=0\) whenever \(k-i\notin J_{r,s}\), where \(J_{r,s}=\{-r,-r+1,\ldots,s\}\).
Thus nonzero entries can occur only on the main diagonal, the first \(r\) lower diagonals and the first \(s\) upper diagonals.
\end{definition}

Let \(A\) be a finite-band matrix and fix \(r,s\) as in Definition~\ref{def:finite-band}. Writing \(t_n^{(j)}=a_{n,n+j}\) for \(j\in J_{r,s}\) and \(n+j\ge1\), and setting \(t_n^{(j)}=0\) when \(n+j<1\), we denote its operator by \(F=F_A\). Then \((Fx)_n=\sum_{j\in J_{r,s},\,n+j\ge1}t_n^{(j)}x_{n+j}\).

Equivalently, \(a_{ik}=t_i^{(k-i)}\) for \(k-i\in J_{r,s}\) and \(a_{ik}=0\) otherwise.

The coordinate formulas give \(F=\sum_{j\in J_{r,s}}D_j\) on \(\ell^0\). If \(F(X)\subseteq Y\), then \(F:X\to Y\) is automatically bounded by the closed graph theorem~\cite[p.~37]{Brezis2011}. Indeed, if \(x^{(m)}\to x\) in \(X\) and \(Fx^{(m)}\to y\) in \(Y\), continuity of coordinate evaluations and the finite row sums yield \(y_n=(Fx)_n\) for every \(n\).

For \(r=s=1\) we use the tridiagonal notation of~\cite{Ramos2025}, with the convention \(b_0=x_0=0\). Thus \((Tx)_n=b_{n-1}x_{n-1}+a_nx_n+c_nx_{n+1}\).

Here \(a=(a_n)_{n\ge1}\), \(b=(b_n)_{n\ge1}\) and \(c=(c_n)_{n\ge1}\) are real sequences of coefficients on the main, lower and upper diagonals, respectively. In particular, \(b_n\) occupies position \((n+1,n)\), whereas \(c_n\) occupies position \((n,n+1)\).
We reserve \(F\) for a general finite-band operator and \(T\) for its tridiagonal specialization. Thus \(T=F_A\) is obtained by choosing
\[
a_{ik}=
\begin{cases}
a_i,&k=i,\\
b_{i-1},&k=i-1\quad(i\ge2),\\
c_i,&k=i+1,\\
0,&|k-i|>1,
\end{cases}
\qquad
A=\begin{pmatrix}
a_1&c_1&0&0&\cdots\\
b_1&a_2&c_2&0&\cdots\\
0&b_2&a_3&c_3&\cdots\\
0&0&b_3&a_4&\ddots\\
\vdots&\vdots&\vdots&\ddots&\ddots
\end{pmatrix}.
\]

\noindent\hspace*{\bodyparindent}Thus \(t_n^{(0)}=a_n\), \(t_n^{(1)}=c_n\), \(t_n^{(-1)}=b_{n-1}\) for \(n\ge2\), and \(t_1^{(-1)}=0\). Let \(R\) and \(L\) be the right and left shifts, \((Rx)_1=0\), \((Rx)_n=x_{n-1}\) for \(n\ge2\), and \((Lx)_n=x_{n+1}\), and let \(M_dx=(d_nx_n)_n\) for \(d\in\{a,b,c\}\). Then, as coordinatewise identities, \(T=M_a+RM_b+M_cL\), \(D_0=M_a\), \(D_{-1}=RM_b\), and \(D_1=M_cL\).

\subsection{Compact operators and essential norms}
\begin{definition}[{\cite[p.~157]{Brezis2011}, \cite{Ramos2025}}]\label{def:essential-norm}

For Banach spaces \(X,Y\), let \(\mathcal L(X,Y)\) denote the bounded linear operators \(S:X\to Y\), equipped with the operator norm \(\|S\|_{X\to Y}=\sup_{x\in B_X}\|Sx\|_Y\).
 An operator \(K\in\mathcal L(X,Y)\) is compact if \(\overline{K(B_X)}\) is compact in \(Y\). Write \(\mathcal K(X,Y)\) for the compact operators. The essential norm of \(S\) is \(\essnorm{S}^{X\to Y}=\inf_{K\in\mathcal K(X,Y)}\|S-K\|_{X\to Y}\), where \(\|S-K\|_{X\to Y}=\sup_{x\in B_X}\|(S-K)x\|_Y\). The superscript \(X\to Y\) distinguishes realizations of the same matrix on different spaces. We omit it when the domain and target are clear.
\end{definition}

\begin{proposition}[{\cite[pp.~157, 159]{Brezis2011}}]\label{prop:compact-ideal}
Let \(E,X,Y,Z\) be Banach spaces, \(S\in\mathcal L(X,Y)\), \(V_1\in\mathcal L(E,X)\), and \(V_2\in\mathcal L(Y,Z)\).
\begin{enumerate}
\item \(\mathcal K(X,Y)\) is a norm-closed linear subspace of \(\mathcal L(X,Y)\) containing every finite-rank operator.
\item If \(S\) is compact, then \(V_2SV_1\) is compact.
\item By~\textnormal{(ii)} and the definition of the essential norm, \(\essnorm{V_2SV_1}\le\|V_2\|\,\essnorm{S}\,\|V_1\|\).
\end{enumerate}
\end{proposition}

\subsection{Reindexed coordinate spaces and multipliers}\label{sec:multipliers}

Let \(\Psi=(\psi_n)_n\) be a second Musielak--Orlicz function. For each \(j\in J_{r,s}\), put \(I_j=\{n\in\N:n+j\ge1\}\), and let \(X_j\) and \(Y_j\) be the Musielak--Orlicz spaces of sequences indexed by \(I_j\), generated by \(\Phi_j=(\varphi_{n+j})_{n\in I_j}\) and \(\Psi_j=(\psi_n)_{n\in I_j}\), respectively, with modulars \(\widetilde{\Phi_j}(z)=\sum_{n\in I_j}\varphi_{n+j}(|z_n|)\) and \(\widetilde{\Psi_j}(w)=\sum_{n\in I_j}\psi_n(|w_n|)\).

Thus \(X_j\) carries the input generators of the \(j\)-th diagonal, whereas \(Y_j\) carries its output generators.

For K\"othe sequence spaces \(X,Y\) on the same index set \(I\), the pointwise multiplier space \(\mathcal M(X,Y)\) consists of all sequences \(d=(d_n)_{n\in I}\) for which \(M_dz=(d_nz_n)_{n\in I}\) defines a bounded map from \(X\) to \(Y\). Its norm is \(\|d\|_{\mathcal M(X,Y)}=\|M_d\|_{X\to Y}\)~\cite{KiwerskiTomaszewski}. Write \(c_{00}(I)\) for the finitely supported sequences on \(I\). Every such sequence is a multiplier, since coordinate evaluations on \(X\) are continuous. If \(|d'_n|\le|d_n|\) for every \(n\) and \(d\in\mathcal M(X,Y)\), the ideal property of \(Y\) gives \(\|M_{d'}z\|_Y\le\|M_dz\|_Y\) for all \(z\in X\).

The space of multiplication operators is closed in \(\mathcal L(X,Y)\). Indeed, if \(M_{d^{(k)}}\to S\) in norm, testing on \(e_n\) gives \(d^{(k)}_n\to d_n=(Se_n)_n\). Evaluating at coordinate \(n\) for an arbitrary \(z\in X\) then gives \((Sz)_n=d_nz_n\). Thus \(\mathcal M(X,Y)\) is complete. The strictly positive sequence \(\sum_{n\in I}2^{-n}e_n/\|e_n\|_{\mathcal M(X,Y)}\)
belongs to \(\mathcal M(X,Y)\) because the series converges absolutely in multiplier norm and hence coordinatewise. This proves that \(\mathcal M(X,Y)\) is a K\"othe sequence space.

For \(j\in J_{r,s}\), write \(\mathcal M_j=\mathcal M(X_j,Y_j)\). Let \(\mathcal M_j^0\) be the closure of \(c_{00}(I_j)\) in the multiplier norm \(\|d\|_{\mathcal M_j}=\sup_{z\in B_{X_j}}\|(d_nz_n)_{n\in I_j}\|_{Y_j}\).

We restrict \(t^{(j)}\) to \(I_j\) in multiplier expressions and write \(t^{(j)}_{>N}=(t_n^{(j)}\mathbf 1_{\{n>N\}})_{n\in I_j}\) for \(N\ge0\).

Using the extended multiplier norm, equal to \(+\infty\) outside \(\mathcal M_j\), define \(\nu_j(N)=\|t^{(j)}_{>N}\|_{\mathcal M_j}\) and \(\mu_j=\lim_N\nu_j(N)\).

The limit exists in \([0,\infty]\) because the multiplier tail norms are nonnegative and nonincreasing. The cutoff \(n>N\) always refers to the output coordinate of the matrix.

\begin{proposition}[{\cite{KiwerskiTomaszewski}}]\label{prop:multiplier-distance}
Let \(Z\) be a K\"othe sequence space on an infinite set \(I\subseteq\N\), put \(Z^0=\overline{c_{00}(I)}^{\|\cdot\|_Z}\), and write \(z_{>N}=z\mathbf 1_{I\cap\{n>N\}}\).
\begin{enumerate}
\item The space \(Z^0\) is given by \(Z^0=\{z\in Z:\lim_{N\to\infty}\|z_{>N}\|_Z=0\}\).
\item For every \(z\in Z\), we have \(\dist_Z(z,Z^0)=\lim_{N\to\infty}\|z_{>N}\|_Z\).
In particular, for \(t^{(j)}\in\mathcal M_j\), \(\mu_j=\dist_{\mathcal M_j}(t^{(j)},\mathcal M_j^0)\), the infimum of \(\|t^{(j)}-d\|_{\mathcal M_j}\) over \(d\in\mathcal M_j^0\).
\end{enumerate}
\end{proposition}

\begin{definition}[{\cite{LesnikTomaszewski2021}}]\label{def:fatou}

A K\"othe sequence space \(Z\) on \(\N\) has the Fatou property if, for every sequence \((z^{(m)})_{m\ge1}\) in \(Z\) such that \(0\le z^{(m)}\uparrow z\) coordinatewise, i.e., \(0\le z^{(m)}_k\uparrow z_k\) for every \(k\in\N\), and \(\sup_m\|z^{(m)}\|_Z<\infty\), one has \(z\in Z\) and \(\|z\|_Z=\lim_{m\to\infty}\|z^{(m)}\|_Z\). If \(Z\) is indexed by \(I\subseteq\N\), the coordinatewise condition is required for every \(k\in I\).
\end{definition}

Musielak--Orlicz sequence spaces have the Fatou property by~\cite[p.~62]{HarjulehtoHasto2019}, applied to counting measure.

The next test shows why finite supports suffice even when \(c_{00}(I_j)\) is not dense in \(X_j\). The crucial property is monotone convergence in the target.

\begin{proposition}\label{prop:modular-multiplier-test}
Fix \(j\in J_{r,s}\), and let \(d=(d_n)_{n\in I_j}\) be a real sequence.
\begin{enumerate}
\item For every \(C>0\), the operator \(M_d:X_j\to Y_j\) is bounded with norm at most \(C\) if and only if
\begin{equation}\label{eq:finite-modular-test}
\sum_{n\in I_j}\psi_n\left(\frac{|d_n|z_n}{C}\right)\le1
\quad\text{whenever}\quad
z\in c_{00}(I_j),\ z_n\ge0,\
\sum_{n\in I_j}\varphi_{n+j}(z_n)\le1.
\end{equation}
\item The multiplier norm \(\|d\|_{\mathcal M_j}\) is the infimum of the constants \(C>0\) satisfying~\eqref{eq:finite-modular-test}, with the infimum understood as \(+\infty\) if no such constant exists.
\end{enumerate}
\end{proposition}

\begin{proof}

If \(\|M_d\|\le C\), applying Proposition~\ref{prop:unit-ball} to \(X_j\) and \(Y_j\) gives~\eqref{eq:finite-modular-test}. Conversely, suppose that~\eqref{eq:finite-modular-test} holds and let \(z\in B_{X_j}\). The ideal property gives \(P_m|z|\in B_{X_j}\) for every \(m\). By~\eqref{eq:finite-modular-test} and Proposition~\ref{prop:unit-ball}, \(\|M_d(P_m|z|)\|_{Y_j}\le C\). Since \(0\le |M_d(P_m|z|)|\uparrow |M_dz|\) coordinatewise, the Fatou property gives \(M_dz\in Y_j\) and \(\|M_dz\|_{Y_j}=\lim_{m\to\infty}\|M_d(P_m|z|)\|_{Y_j}\le C\). This proves~\textnormal{(i)}. Taking the infimum over all admissible \(C>0\) gives~\textnormal{(ii)}.
\end{proof}

For a coefficient sequence \(d\), write \(d_{>N}=(d_n\mathbf1_{\{n>N\}})_n\). For \(d=a,b,c\), put \(d^*=\limsup_{n\to\infty}|d_n|\).

\subsection{Standard coordinate-tail facts}

The tail characterization of \(Y^0\) is Proposition~\ref{prop:multiplier-distance}~\textnormal{(i)}. The essential-norm formula of Al Alam et al.~\cite{AlAlamEtAl2018} applies to \(K:E\to Y^0\) in~\textnormal{(i)} and to \(S:E\to Y\) when \(Y=Y^0\) in~\textnormal{(ii)}: in each case the target has a coordinate basis with contractive tail projections.

\begin{proposition}\label{prop:standard-tails}
Let \(Y\) be a K\"othe sequence space, put \(Y^0=\overline{c_{00}}^{\|\cdot\|_Y}\), and let \(S:E\to Y\) be a bounded operator from a Banach space \(E\).
\begin{enumerate}
\item We have \(Y^0=\{y\in Y:\|Q_Ny\|_Y\to0\}\).

If \(K:E\to Y\) is compact and \(K(E)\subseteq Y^0\), then \(\|Q_NK\|\to0\).
\item The tail norms \(\|Q_NS\|\) decrease, and the finite-rank truncations \(P_NS\) give \(\essnorm{S}\le\lim_N\|Q_NS\|\). If \(Y^0=Y\), then \(\essnorm{S}^{E\to Y}=\lim_{N\to\infty}\|Q_NS\|_{E\to Y}\),
and \(S\) is compact if and only if \(\|Q_NS\|\to0\).
\end{enumerate}
\end{proposition}

\subsection{Classical multipliers between power sequence spaces}

For \(1\le p<q<\infty\), put \(r_{p,q}=pq/(q-p)\), so \(1/r_{p,q}=1/p-1/q\).

This notation distinguishes the multiplier exponent from the bandwidth parameter \(r\).

\begin{lemma}[{\cite{KiwerskiTomaszewski}}]\label{lem:power-multipliers}
Let \(d=(d_k)_{k\ge1}\) be a real sequence and define \(M_dz=(d_kz_k)_{k\ge1}\).
\begin{enumerate}
\item Suppose \(1\le p\le q<\infty\).
\begin{enumerate}
\renewcommand{\labelenumii}{\textnormal{(\alph{enumii})}}
\item \(d\in\ell_\infty\) if and only if \(M_d:\ell_p\to\ell_q\) is bounded. In this case, \(\|M_d\|=\|d\|_\infty\) and \(\essnorm{M_d}=\limsup_{k\to\infty}|d_k|\).
\item \(d\in c_0\) if and only if \(M_d:\ell_p\to\ell_q\) is compact.
\end{enumerate}
\item Suppose \(1\le p<q<\infty\). Then \(d\in\ell_{r_{p,q}}\) if and only if \(M_d:\ell_q\to\ell_p\) is compact. By Pitt's theorem~\cite{Delpech2009}, compactness in this direction is equivalent to boundedness. In this case, \(\|M_d\|=\|d\|_{r_{p,q}}\).
\end{enumerate}
\end{lemma}

\section{Main results}\label{sec:main}
\subsection{The multiplier criterion for a finite band}
\begin{theorem}\label{thm:mo-band}
Let \(\Phi=(\varphi_n)_n\) and \(\Psi=(\psi_n)_n\) be Musielak--Orlicz functions, and let \(F\) be a finite-band operator as in Section~\ref{sec:band}. Use the spaces and coefficient sequences of Section~\ref{sec:multipliers}.
\begin{enumerate}
\renewcommand{\theenumi}{\roman{enumi}}
\item The operator \(F:\ell_\Phi\to\ell_\Psi\) is bounded if and only if \(t^{(j)}\in\mathcal M_j\) for every \(j\in J_{r,s}\). In that case, \(\max_j\|t^{(j)}\|_{\mathcal M_j}\le\|F\|\le\sum_j\|t^{(j)}\|_{\mathcal M_j}\), where \(j\) ranges over \(J_{r,s}\).

If \(F\) is bounded, then for every \(N\ge0\), \(\max_j\nu_j(N)\le\|Q_NF\|\le\sum_j\nu_j(N)\).

\item\label{itm:mo-band-compact}
The matrix \(F\) is compact if and only if \(\mu_j=0\) for every \(j\in J_{r,s}\). Equivalently, \(t^{(j)}\in\mathcal M_j^0\) for every \(j\in J_{r,s}\).

\item If \(F\) is bounded and \(\Psi\in\delta_2\), then \(\essnorm{F}=\lim_N\|Q_NF\|\). Moreover, \(\essnorm{D_j}=\essnorm{M_{t^{(j)}}}=\mu_j\) for every \(j\in J_{r,s}\),
where \(M_{t^{(j)}}:X_j\to Y_j\). In particular, \(\max_j\mu_j\le\essnorm{F}\le\sum_j\mu_j\), with \(j\in J_{r,s}\).
\end{enumerate}
\end{theorem}

\begin{remark}
Parts~\textnormal{(i)} and~\textnormal{(ii)} impose no doubling condition. The target hypothesis in~\textnormal{(iii)} is sufficient, and Example~\ref{ex:target-hypothesis} shows why some restriction is needed in general. Proposition~\ref{prop:comparison-tails} gives another sufficient condition, reflexivity of the domain, and sharp estimates without doubling.
\end{remark}

\subsection{Finite-band operators on weighted Orlicz spaces}

\begin{corollary}\label{cor:external-multiplier}
Let \(\varphi,\psi\) be Orlicz functions, let \(\omega,\omega'\) be positive weights, and let \(F\) be a finite-band matrix operator as in Section~\ref{sec:band}. For each \(j\in J_{r,s}\) and \(N\ge0\), let \(m_j(N)\) be the infimum of the constants \(\lambda>0\) for which
\begin{equation}\label{eq:external-modular-test}
\sum_{n\in I_j}\omega_{n+j}\varphi(z_n)\le1
\quad\Longrightarrow\quad
\sum_{\substack{n\in I_j\\n>N}}\omega'_n
\psi\left(\frac{|t_n^{(j)}|z_n}{\lambda}\right)\le1
\end{equation}
for every finitely supported nonnegative sequence \(z\) on \(I_j\), with infimum \(+\infty\) when no such constant exists. Then
\begin{enumerate}
\item \(F:\ell_\varphi(\omega)\to\ell_\psi(\omega')\) is bounded if and only if \(m_j(0)<\infty\) for every \(j\in J_{r,s}\).
\item \(F:\ell_\varphi(\omega)\to\ell_\psi(\omega')\) is compact if and only if \(\lim_{N\to\infty}m_j(N)=0\) for every \(j\in J_{r,s}\).
\item If \((\omega'_n\psi)_n\in\delta_2\) and \(F\) is bounded, put \(L_j=\lim_N m_j(N)\) for \(j\in J_{r,s}\). Then \(\essnorm{D_j}=L_j\) and \(\max_j L_j\le\essnorm{F}\le\sum_j L_j\).
\end{enumerate}
\end{corollary}

\subsection{Operators involving weighted supremum spaces}\label{sec:mixed}

Fix \(\Phi=(\varphi_n)_n\), a weight \(v=(v_n)_n\) and a finite-band matrix \(F\). The weight \(v\) is independent of the normalizing sequence \(\delta=(\|e_n\|_\Phi)_n\). For the mapping into \(\ell_\infty(v)\), define the row functionals and their norms by \(f_k(x)=v_k(Fx)_k=v_k\sum_{j\in J_{r,s},\,k+j\ge1}t_k^{(j)}x_{k+j}\) and \(h_k=\|f_k\|_{(\ell_\Phi)^*}\).

Each \(f_k\) has finite support and is continuous by the coordinate bound. For \(j\in J_{r,s}\), define the scaled diagonals by \(\tau_k^{(j)}=|t_k^{(j)}|v_k/\delta_{k+j}\) if \(k+j\ge1\), and set \(\tau_k^{(j)}=0\) otherwise.

Each row satisfies \(\max_j\tau_k^{(j)}\le h_k\le\sum_j\tau_k^{(j)}\), with \(j\in J_{r,s}\).

For the tridiagonal matrix \(F=T\), write
\(\widetilde a_n=|a_n|v_n/\delta_n\),
\(\widetilde b_n=|b_n|v_{n+1}/\delta_n\) and
\(\widetilde c_n=|c_n|v_n/\delta_{n+1}\), with \(\widetilde b_0=0\).
Thus \(\tau_k^{(0)}=\widetilde a_k\), \(\tau_k^{(-1)}=\widetilde b_{k-1}\) and \(\tau_k^{(1)}=\widetilde c_k\).

\begin{theorem}\label{thm:supremum}
Let \(\Phi=(\varphi_n)_n\) be a Musielak--Orlicz function, let \(v\) be a positive weight, and let \(F\) be a finite-band matrix operator. Use the row functionals \(f_k\), their norms \(h_k\), and the scaled diagonals \(\tau^{(j)}\) defined above. For each \(j\in J_{r,s}\), set \(u_n^{(j)}=t_n^{(j)}/v_{n+j}\) if \(n+j\ge1\) and \(u_n^{(j)}=0\) otherwise.
\begin{enumerate}
\renewcommand{\labelenumi}{\textnormal{(\Alph{enumi})}}
\item \textnormal{Operators from \(\ell_\infty(v)\) into \(\ell_\Phi\).}
\begin{enumerate}
\item \(F:\ell_\infty(v)\to\ell_\Phi\) is bounded if and only if \(u^{(j)}\in\ell_\Phi\) for every \(j\in J_{r,s}\). In this case, \(\max_j\|u^{(j)}\|_\Phi\le\|F\|\le\sum_j\|u^{(j)}\|_\Phi\), with \(j\in J_{r,s}\).
\item \(F:\ell_\infty(v)\to\ell_\Phi\) is compact if and only if \(u^{(j)}\in h_\Phi\) for every \(j\in J_{r,s}\).
\item For bounded \(F\) and \(N\ge0\),
\(\max_j\|Q_Nu^{(j)}\|_\Phi\le\|F-P_NF\|\le\sum_j\|Q_Nu^{(j)}\|_\Phi\).
\item If \(\Phi\in\delta_2\), boundedness and compactness of \(F:\ell_\infty(v)\to\ell_\Phi\) are equivalent. Both are characterized by \(u^{(j)}\in\ell_\Phi\) for every \(j\in J_{r,s}\).
\end{enumerate}
\item \textnormal{Operators from \(\ell_\Phi\) into \(\ell_\infty(v)\).} For bounded \(F\), put \(H=\limsup_{k\to\infty}h_k\).
\begin{enumerate}
\item \(F:\ell_\Phi\to\ell_\infty(v)\) is bounded if and only if \(\tau^{(j)}\in\ell_\infty\) for every \(j\in J_{r,s}\), equivalently \(\sup_kh_k<\infty\). For bounded \(F\), \(\|F\|=\sup_kh_k\).
\item If \(F\) is bounded, then \(\tfrac12H\le\essnorm{F}^{\ell_\Phi\to\ell_\infty(v)}\le H\).
\item \(F:\ell_\Phi\to\ell_\infty(v)\) is compact if and only if \(\lim_{k\to\infty}\tau_k^{(j)}=0\) for every \(j\in J_{r,s}\). For \(F=T\), this means that \(\widetilde a_n\), \(\widetilde b_n\) and \(\widetilde c_n\) all tend to zero.
\item If \(F\) is bounded and \(\Phi\in\delta_2\), then \(F(\ell_\Phi)\subseteq c_0(v)\) and \(\essnorm{F}^{\ell_\Phi\to c_0(v)}=H\).
\item If \(F\) is bounded and \(\widehat e_n\rightharpoonup0\) in \(\ell_\Phi\), then
\(\essnorm{F}^{\ell_\Phi\to\ell_\infty(v)}=H\).
\end{enumerate}
\end{enumerate}
\end{theorem}

For \(\Phi=\Phi^\omega\), diagonal membership is the series condition \(\sum_n\omega_n\varphi(\lambda|u_n^{(j)}|)<\infty\) for some \(\lambda>0\), and membership in the heart requires it for every \(\lambda>0\).

The normalized vectors of a shrinking basis are weakly null~\cite[p.~8]{LindenstraussTzafriri1977}. In particular, this holds for a coordinate basis in a reflexive space~\cite[pp.~9--10]{LindenstraussTzafriri1977}. Remark~\ref{rem:weak-no-delta2} illustrates weak nullness outside \(\delta_2\). Example~\ref{rem:half} shows that the lower constant in Theorem~\ref{thm:supremum}~\textnormal{(B)(ii)} is sharp.

\section{Auxiliary results and proofs}\label{sec:auxiliary}
\subsection{Diagonal extraction and compact output tails}

\begin{lemma}\label{lem:diagonals}
Let \(X\) and \(Y\) be K\"othe sequence spaces, and let \(F\) be a finite-band operator as in Section~\ref{sec:band}.
\begin{enumerate}
\item The operator \(F:X\to Y\) is bounded if and only if every \(D_j:X\to Y\) is bounded. In that case, \(\max_j\|D_j\|\le\|F\|\le\sum_j\|D_j\|\), with \(j\in J_{r,s}\).
\item A bounded operator \(F\) is compact if and only if every \(D_j\) is compact, and its essential norm satisfies \(\max_j\essnorm{D_j}\le\essnorm{F}\le\sum_j\essnorm{D_j}\).
\end{enumerate}
\end{lemma}

\begin{proof}
Set \(q=r+s+1\), and let \([k]_q\in\{0,\ldots,q-1\}\) denote the residue of an integer \(k\) modulo \(q\). For \(\sigma=(\sigma_0,\ldots,\sigma_{q-1})\in\{-1,1\}^q\), define \(U_\sigma\) on \(X\) and \(V_{\sigma,j}\) on \(Y\) by
\((U_\sigma x)_k=\sigma_{[k]_q}x_k\) and \((V_{\sigma,j}y)_n=\sigma_{[n+j]_q}y_n\).
These sign changes are linear isometries by the K\"othe property. For bounded \(S:X\to Y\), let \(\mathcal E_j(S)=2^{-q}\sum_\sigma V_{\sigma,j}SU_\sigma\), summing over all sign vectors. The map \(\mathcal E_j\) is linear, contractive by the triangle inequality, and preserves compactness by Proposition~\ref{prop:compact-ideal}~\textnormal{(i)--(ii)}.

For integers \(0\le\alpha,\beta<q\), the average \(2^{-q}\sum_\sigma\sigma_\alpha\sigma_\beta\) is one if \(\alpha=\beta\) and zero otherwise. In the first case every summand is one. In the second, reversing the \(\alpha\)-th sign pairs each summand with its negative.

Suppose \(F:X\to Y\) is bounded. For each \(n\), the \(n\)-th coordinate of \(\mathcal E_j(F)x\) is the finite sum
\[
\sum_{\substack{k\in J_{r,s}\\n+k\ge1}}t_n^{(k)}x_{n+k}
\left(2^{-q}\sum_{\sigma\in\{-1,1\}^q}
\sigma_{[n+j]_q}\sigma_{[n+k]_q}\right).
\]

\noindent\hspace*{\bodyparindent}Distinct \(j,k\in J_{r,s}\) satisfy \(0<|j-k|\le q-1\), so \(n+j\) and \(n+k\) have different residues modulo \(q\). By the preceding identity, the parenthesized average equals one when \(k=j\) and zero otherwise. Thus \(\mathcal E_j(F)=D_j\) on all of \(X\). In particular, \(D_j\) maps \(X\) into \(Y\) and \(\|D_j\|\le\|F\|\). Conversely, if every \(D_j\) is bounded, their finite sum is bounded and equals \(F\). This also gives the upper estimate in part~\textnormal{(i)}.

If \(F\) is compact, then every \(D_j=\mathcal E_j(F)\) is compact. The converse follows by summation. For compact \(K:X\to Y\), the compact operator \(\mathcal E_j(K)\) gives \(\essnorm{D_j}\le\|\mathcal E_j(F-K)\|\le\|F-K\|\). Taking the infimum over \(K\) proves the lower estimate in part~\textnormal{(ii)}. For the upper estimate, given \(\varepsilon>0\), choose compact \(K_j\) with \(\|D_j-K_j\|<\essnorm{D_j}+\varepsilon/q\). Their sum \(K\) is compact, and \(\|F-K\|\le\sum_j\|D_j-K_j\|<\sum_j\essnorm{D_j}+\varepsilon\). Let \(\varepsilon\downarrow0\).
\end{proof}

For the relation between the following lemma and the pointwise criterion in~\cite{Quevedo2026}, see Section~\ref{sec:pointwise-comparison}.

\begin{lemma}\label{thm:tail}
Let \(X,Y\) be K\"othe sequence spaces, let \(F:X\to Y\) be a bounded finite-band matrix operator, and put \(Y^0=\overline{c_{00}}^{\|\cdot\|_Y}\).
\begin{enumerate}
\item The operator \(F\) is compact if and only if \(\lim_{N\to\infty}\|Q_NF\|=0\).
\item If \(F\) is compact, then \(F(X)\subseteq Y^0\).
\end{enumerate}
\end{lemma}

\begin{proof}
If \(\|Q_NF\|\to0\), then \(F\) is the norm limit of the finite-rank operators \(P_NF\), so \(F\) is compact. Conversely, suppose \(F\) is compact, and fix \(x\in X\). The sequence \((P_mx)_m\) is bounded, so \((FP_mx)_m\) has a norm-convergent subsequence. For each fixed output coordinate \(n\), the finite-band formula gives \((FP_mx)_n=(Fx)_n\) for all sufficiently large \(m\). Continuity of coordinate evaluations therefore identifies the norm limit as \(Fx\). Every \(FP_mx\) is finitely supported because \(F\) has finite bandwidth. Hence \(Fx\in Y^0\), and Proposition~\ref{prop:standard-tails}~\textnormal{(i)} gives \(\|Q_NF\|\to0\).
\end{proof}

The following cases are used below. Part~\textnormal{(i)} specializes Lemma~\ref{thm:tail}. Part~\textnormal{(ii)} uses the coordinate-basis formula of Al Alam et al.~\cite{AlAlamEtAl2018} together with Proposition~\ref{thm:heart}. Part~\textnormal{(iii)} is the formula of Axler, Jewell and Shields~\cite{AxlerJewellShields1980} under the isometry \(z\mapsto(v_nz_n)_n\).

\begin{lemma}\label{cor:operator-tails}
Let \(\Psi=(\psi_n)_n\) be a Musielak--Orlicz function, let \(X\) be a K\"othe sequence space, and let \(E\) be a Banach space.
\begin{enumerate}
\item A bounded finite-band matrix operator \(F:X\to\ell_\Psi\) is compact if and only if \(\|Q_NF\|\to0\).
\item If \(\Psi\in\delta_2\), then every bounded operator \(S:E\to\ell_\Psi\) satisfies \(\essnorm{S}=\lim_N\|Q_NS\|\).
\item For any positive weight \(v\), a bounded operator \(S:E\to c_0(v)\) satisfies \(\essnorm{S}=\lim_N\|Q_NS\|\), with both norms taken for maps into \(c_0(v)\).
\end{enumerate}
\end{lemma}

\subsection{Reindexing and the general multiplier criterion}\label{sec:mo}

\begin{lemma}\label{lem:reindexing}
Let \(\Phi=(\varphi_n)_n\) and \(\Psi=(\psi_n)_n\) be Musielak--Orlicz functions, fix \(j\in J_{r,s}\), and use the spaces and coefficient sequences of Section~\ref{sec:multipliers}.
\begin{enumerate}
\item The operator \(D_j:\ell_\Phi\to\ell_\Psi\) is bounded if and only if \(M_{t^{(j)}}:X_j\to Y_j\) is bounded. When they are bounded, \(\|D_j\|=\|t^{(j)}\|_{\mathcal M_j}\) and \(\essnorm{D_j}=\essnorm{M_{t^{(j)}}}\).
\item These operators are compact simultaneously.
\item If \(D_j\) is bounded, then \(\|Q_ND_j\|=\nu_j(N)\) for every \(N\ge0\).
\end{enumerate}
\end{lemma}

\begin{proof}
Define \(R_j:\ell_\Phi\to X_j\) and \(\mathcal R_j:\ell_\Psi\to Y_j\) by \((R_jx)_n=x_{n+j}\) and \((\mathcal R_jy)_n=y_n\) for \(n\in I_j\). Let \(S_j:X_j\to\ell_\Phi\) insert \(z_n\) at coordinate \(n+j\), with all remaining coordinates zero, and let \(E_j:Y_j\to\ell_\Psi\) be extension by zero outside \(I_j\). The defining modulars show that all four maps are contractions, \(S_j,E_j\) are isometries, and \(R_jS_j=I_{X_j}\), \(\mathcal R_jE_j=I_{Y_j}\). Coordinatewise, \(D_j=E_jM_{t^{(j)}}R_j\) and \(M_{t^{(j)}}=\mathcal R_jD_jS_j\). These factorizations give the boundedness equivalence. Taking norms and applying Proposition~\ref{prop:compact-ideal}~\textnormal{(iii)} in both directions gives both norm equalities. Proposition~\ref{prop:compact-ideal}~\textnormal{(ii)} also gives simultaneous compactness. Finally, applying the norm equality to the diagonal with coefficients \(t^{(j)}_{>N}\), which is \(Q_ND_j\), yields \(\|Q_ND_j\|=\nu_j(N)\).
\end{proof}

\subsection{Proofs of the main results}\label{sec:main-proofs}

\begin{proof}[Proof of Theorem~\ref{thm:mo-band}]
For part~\textnormal{(i)}, combine Lemmas~\ref{lem:diagonals} and~\ref{lem:reindexing} to obtain the boundedness criterion and the identity \(\|D_j\|=\|t^{(j)}\|_{\mathcal M_j}\). Applying Lemma~\ref{lem:diagonals}~\textnormal{(i)} to \(F\) and \(Q_NF\) gives the norm and tail estimates, since \(\|Q_ND_j\|=\nu_j(N)\).

For~\textnormal{(ii)}, if \(\mu_j=0\), then \(t^{(j)}\in\mathcal M_j\) since some tail has finite multiplier norm and the rest has finite support. Thus each condition implies boundedness of \(F\). By Lemma~\ref{cor:operator-tails}~\textnormal{(i)} and the tail estimates in part~\textnormal{(i)}, \(F\) is compact if and only if \(\mu_j=0\) for every \(j\in J_{r,s}\), since \(J_{r,s}\) is finite. The second equivalence in Theorem~\ref{thm:mo-band}~\textnormal{(\ref{itm:mo-band-compact})} follows from Proposition~\ref{prop:multiplier-distance}~\textnormal{(ii)} and the closedness of \(\mathcal M_j^0\).

For~\textnormal{(iii)}, assume \(\Psi\in\delta_2\). Lemma~\ref{cor:operator-tails}~\textnormal{(ii)} gives \(\essnorm{F}=\lim_N\|Q_NF\|\). Applied to \(D_j\), together with \(\|Q_ND_j\|=\nu_j(N)\) from Lemma~\ref{lem:reindexing}, it gives \(\essnorm{D_j}=\lim_N\nu_j(N)=\mu_j\). Lemma~\ref{lem:reindexing} transfers this equality to \(M_{t^{(j)}}\). Finally, the diagonal estimates in Lemma~\ref{lem:diagonals}~\textnormal{(ii)} give the bounds in part~\textnormal{(iii)}.
\end{proof}

\begin{remark}\label{rem:kt}
For a single multiplier, the equality \(\essnorm{M_{t^{(j)}}}=\mu_j\) also follows from~\cite{KiwerskiTomaszewski}. Both reindexed spaces have the Fatou property and \(Y_j\) is separable when \(\Psi\in\delta_2\). Section~\ref{sec:related} discusses the scope of this formula.
\end{remark}

\begin{proof}[Proof of Corollary~\ref{cor:external-multiplier}]
Substitute \(\varphi_n=\omega_n\varphi\) and \(\psi_n=\omega'_n\psi\) in Proposition~\ref{prop:modular-multiplier-test} with \(d=t^{(j)}_{>N}\). We obtain \(m_j(N)=\nu_j(N)\) for every \(N\ge0\), allowing the value \(+\infty\). All three assertions now follow from Theorem~\ref{thm:mo-band}.
\end{proof}

\begin{proof}[Proof of Theorem~\ref{thm:supremum}]
Part \textnormal{(A)}.
Fix \(j\in J_{r,s}\). If \(u^{(j)}\in\ell_\Phi\), then for every \(x\in\ell_\infty(v)\), the coordinatewise inequality \(|D_jx|\le\|x\|_{\infty,v}|u^{(j)}|\) and the ideal property imply \(\|D_jx\|_\Phi\le\|x\|_{\infty,v}\|u^{(j)}\|_\Phi\). Conversely, the vector \(x^*=(1/v_k)_{k\ge1}\) has \(\|x^*\|_{\infty,v}=1\) and satisfies \(D_jx^*=u^{(j)}\). Therefore \(D_j:\ell_\infty(v)\to\ell_\Phi\) is bounded exactly when \(u^{(j)}\in\ell_\Phi\), and then \(\|D_j\|=\|u^{(j)}\|_\Phi\).

Assertion~\textnormal{(i)} follows from Lemma~\ref{lem:diagonals}.

For~\textnormal{(ii)}, membership of \(u^{(j)}\) in \(h_\Phi\) implies boundedness of \(D_j\) by part~\textnormal{(i)}. For each bounded diagonal, applying this norm identity after truncation gives \(\|Q_ND_j\|=\|Q_Nu^{(j)}\|_\Phi\). By Lemma~\ref{cor:operator-tails}~\textnormal{(i)} and Proposition~\ref{thm:heart}~\textnormal{(i)}, compactness of \(D_j\) is equivalent to \(u^{(j)}\in h_\Phi\). Apply Lemma~\ref{lem:diagonals} to finish the proof of~\textnormal{(ii)}.

For~\textnormal{(iii)}, the matrix \(Q_NF\) has diagonal operators \(Q_ND_j\). Apply Lemma~\ref{lem:diagonals}~\textnormal{(i)} to \(Q_NF\) and use \(\|Q_ND_j\|=\|Q_Nu^{(j)}\|_\Phi\). Finally, under \(\Phi\in\delta_2\), Proposition~\ref{thm:heart} gives \(\ell_\Phi=h_\Phi\), so~\textnormal{(iv)} follows from~\textnormal{(i)} and~\textnormal{(ii)}.

Part \textnormal{(B)}.
Throughout, operator norms and essential norms are taken from \(\ell_\Phi\) to \(\ell_\infty(v)\), unless another target is specified.

Testing \(f_k\) on each normalized coordinate vector \(\widehat e_{k+j}\) with \(k+j\ge1\) gives the stated lower bound for \(h_k\). Applying the coordinate bound to the individual terms gives the upper bound. Since the band is finite, \(\sup_kh_k<\infty\) is equivalent to boundedness of all \(\tau^{(j)}\).

Taking suprema over \(k\) and over the unit ball in \(v_k|(Fx)_k|=|f_k(x)|\) gives the boundedness criterion in~\textnormal{(i)}. For bounded \(F\), we obtain \(\|F\|=\sup_k h_k\) and \(\|Q_NF\|=\sup_{k>N}h_k\). Since \(P_NF\) has finite rank, \(\essnorm{F}\le\lim_N\|Q_NF\|=H\).

For the lower bound in~\textnormal{(ii)}, choose an increasing sequence \((k_i)\) with \(k_1>r+s\), \(k_{i+1}-k_i\ge2(r+s)+1\) and \(h_{k_i}\to H\). Let \(\Lambda_i=\{k_i-r,\ldots,k_i+s\}\), and let \(\Pi_i\) be the coordinate projection onto \(\Lambda_i\). Since \(f_{k_i}\circ\Pi_i=f_{k_i}\) and \(\Pi_i\) is contractive, there is \(x^{(i)}\in B_{\ell_\Phi}\) with \(\supp x^{(i)}\subseteq\Lambda_i\) and \(|f_{k_i}(x^{(i)})|\ge h_{k_i}-\eta_i\), where \(\eta_i=1/i\). The vector \(Fx^{(i)}\) is supported in \(\{k_i-r-s,\ldots,k_i+r+s\}\subseteq\N\), and these sets are pairwise disjoint. For \(i\ne l\), evaluation at \(k_i\) thus gives \(\|F(x^{(i)}-x^{(l)})\|_{\infty,v}\ge h_{k_i}-\eta_i\).

Let \(K\) be compact. Passing to a subsequence, which preserves the properties above, we may assume that \((Kx^{(i)})\) converges in norm. Since \(\|x^{(i)}-x^{(l)}\|_\Phi\le2\), the inequality
\(2\|F-K\|\ge h_{k_i}-\eta_i-\|Kx^{(i)}-Kx^{(l)}\|_{\infty,v}\) holds.

Taking \(l=i+1\) and letting \(i\to\infty\) gives \(2\|F-K\|\ge H\), and hence \(\essnorm{F}\ge H/2\).

For~\textnormal{(iii)}, if \(F\) is compact, the lower bound gives \(H=0\), so every scaled diagonal tends to zero by the lower bound for \(h_k\). Conversely, if all scaled diagonals tend to zero, they are bounded. Part~\textnormal{(i)} gives boundedness of \(F\), and the upper bound for \(h_k\) gives \(h_k\to0\). Thus \(\|F-P_NF\|\to0\), which proves compactness.

For~\textnormal{(iv)}, if \(\Phi\in\delta_2\), then \(c_{00}\) is dense in \(\ell_\Phi\) by Proposition~\ref{thm:heart}, \(F\) maps \(c_{00}\) into \(c_{00}\subseteq c_0(v)\), and \(c_0(v)\) is closed in \(\ell_\infty(v)\). Hence \(F(\ell_\Phi)\subseteq c_0(v)\). Lemma~\ref{cor:operator-tails}~\textnormal{(iii)} gives \(\essnorm{F}^{\ell_\Phi\to c_0(v)}=\lim_N\|Q_NF\|=H\), since \(\|Q_NF\|=\sup_{k>N}h_k\). This equality concerns compact approximants with values in \(c_0(v)\); the essential norm into \(\ell_\infty(v)\) may differ.

For~\textnormal{(v)}, assume that \(\widehat e_n\rightharpoonup0\). Write \(x^{(i)}=\sum_{n\in\Lambda_i}\alpha_{i,n}\widehat e_n\) with \(\alpha_{i,n}=x^{(i)}_n\delta_n\). Then \(|\alpha_{i,n}|\le1\) by the coordinate bound, so \(|f(x^{(i)})|\le(r+s+1)\max_{n\in\Lambda_i}|f(\widehat e_n)|\to0\) for every \(f\in(\ell_\Phi)^*\). Thus \(x^{(i)}\rightharpoonup0\). For compact \(K\), weak nullness gives \(\|Kx^{(i)}\|_{\infty,v}\to0\). Since \(x^{(i)}\) lies in the unit ball, \(\|F-K\|\ge h_{k_i}-\eta_i-\|Kx^{(i)}\|_{\infty,v}\). Letting \(i\to\infty\) gives \(\essnorm{F}\ge H\), as required.
\end{proof}

\section{Consequences of the main results}\label{sec:consequences}

\subsection{Modular tests and tridiagonal self-maps}\label{sec:selfmap}

\begin{corollary}\label{cor:modular-compactness}
Suppose \(F:\ell_\Phi\to\ell_\Psi\) is a bounded finite-band matrix operator. Then \(F\) is compact if and only if, for every \(\varepsilon>0\), there exists \(N\) such that, for every \(j\in J_{r,s}\) and every finitely supported nonnegative sequence \(z\) on \(I_j\),
\begin{equation}\label{eq:modular-compactness}
\sum_{n\in I_j}\varphi_{n+j}(z_n)\le1
\quad\Longrightarrow\quad
\sum_{\substack{n\in I_j\\n>N}}
\psi_n\left(\frac{|t_n^{(j)}|z_n}{\varepsilon}\right)\le1.
\end{equation}
\end{corollary}

\begin{proof}
By Proposition~\ref{prop:modular-multiplier-test}, condition~\eqref{eq:modular-compactness} is equivalent to \(\nu_j(N)\le\varepsilon\) for every \(j\in J_{r,s}\). Since \(J_{r,s}\) is finite and each \(\nu_j\) is nonincreasing, the asserted quantifiers are equivalent to \(\nu_j(N)\to0\) for each \(j\). Now apply Theorem~\ref{thm:mo-band}~\textnormal{(\ref{itm:mo-band-compact})}.
\end{proof}

For tridiagonal self-maps, write \(\mathcal U=\{t\in c_{00}\cap B_{\ell_\Phi}:t\ge0\}\), with the inequality understood coordinatewise.

\begin{corollary}\label{cor:selfmap}
Assume \(\Phi\in\delta_2\), and let \(T\) be the tridiagonal matrix of Section~\ref{sec:band}. For \(N\ge0\), set \(\nu_0(N)=\sup_{n>N}|a_n|\) and
\begin{align}
\nu_{-1}(N)&=\inf\biggl\{\lambda>0:\quad
\sum_{n\ge\max\{1,N\}}\varphi_{n+1}\bigl(|b_n|t_n/\lambda\bigr)\le1
\quad\text{for every }t\in\mathcal U\biggr\},\label{eq:BN}\\
\nu_1(N)&=\inf\biggl\{\lambda>0:\quad
\sum_{n>N}\varphi_n\bigl(|c_n|t_{n+1}/\lambda\bigr)\le1
\quad\text{for every }t\in\mathcal U\biggr\},\label{eq:CN}
\end{align}
where an empty-set infimum is \(+\infty\). Then
\begin{enumerate}
\item The matrix, initially defined on \(c_{00}\), extends to a bounded operator on \(\ell_\Phi\) if and only if \(\nu_0(0)\), \(\nu_{-1}(0)\) and \(\nu_1(0)\) are finite. The extension is unique, and it acts on all of \(\ell_\Phi\) by the coordinatewise formula of Section~\ref{sec:band}.
\item For bounded \(T:\ell_\Phi\to\ell_\Phi\) and every \(N\ge0\), we have \(\nu_0(N)=\|Q_NM_a\|\), \(\nu_{-1}(N)=\|Q_NRM_b\|\) and \(\nu_1(N)=\|Q_NM_cL\|\). Both tails give \(\essnorm{T}=\lim_N\|Q_NT\|=\lim_N\|TQ_N\|\). Put \(\mu_j=\lim_N\nu_j(N)\) for \(j=-1,0,1\). Then \(\essnorm{M_a}=\mu_0\), \(\essnorm{RM_b}=\mu_{-1}\) and \(\essnorm{M_cL}=\mu_1\), with \(\max_j\mu_j\le\essnorm{T}\le\sum_j\mu_j\). Thus \(T\) is compact exactly when all three limits vanish.
\end{enumerate}
\end{corollary}

\begin{proof}
Apply Theorem~\ref{thm:mo-band} with \(\Psi=\Phi\) and \(r=s=1\). For \(j=0\), the ideal property and tests on \(\widehat e_n\) give \(\|t^{(0)}_{>N}\|_{\mathcal M_0}=\nu_0(N)\). For \(j=\pm1\), the map \(t\mapsto(t_{n+j})_{n\in I_j}\) takes \(\mathcal U\) onto the set of admissible \(z\) in~\eqref{eq:finite-modular-test}. Indeed, inserting \(z_n\) at position \(n+j\) and setting the remaining entries to zero gives a preimage in \(\mathcal U\). For \(j=-1\) an input at position \(n\) contributes to output \(n+1\), so the cutoff is \(n\ge\max\{1,N\}\). For \(j=1\) the input at position \(n+1\) contributes to output \(n>N\). Thus the two tests are precisely~\eqref{eq:BN} and~\eqref{eq:CN}. Proposition~\ref{prop:modular-multiplier-test} gives \(\|t^{(j)}_{>N}\|_{\mathcal M_j}=\nu_j(N)\), including the possible value \(+\infty\).

By Theorem~\ref{thm:mo-band}~\textnormal{(i)}, \(T\) is bounded on \(\ell_\Phi\) if and only if \(\nu_j(0)<\infty\) for \(j=0,\pm1\). By density of \(c_{00}\) (Proposition~\ref{thm:heart}), boundedness on \(c_{00}\) gives a unique bounded extension \(\overline Tx=\lim_mTP_mx\). Since \((TP_mx)_i=(Tx)_i\) for \(m\ge i+1\), continuity of coordinate evaluations gives \(\overline T=T\). In~\textnormal{(ii)}, the identities for \(\nu_j(N)\) follow from Lemma~\ref{lem:reindexing}. Theorem~\ref{thm:mo-band}~\textnormal{(iii)} gives the essential norms and Theorem~\ref{thm:mo-band}~\textnormal{(\ref{itm:mo-band-compact})} the compactness criterion.

For the input tails, \(TP_Nx\) is supported in the first \(N+1\) coordinates, and the first \(N\) coordinates of \(TQ_{N+1}x\) vanish. Hence \(Q_{N+1}T=Q_{N+1}TQ_N\) and \(TQ_{N+1}=Q_NTQ_{N+1}\), so \(\|Q_{N+1}T\|\le\|TQ_N\|\) and \(\|TQ_{N+1}\|\le\|Q_NT\|\). Both sequences are nonincreasing, because \(Q_{N+1}=Q_{N+1}Q_N=Q_NQ_{N+1}\) and the tails are contractions, so their limits coincide.
\end{proof}

\begin{remark}
For a bounded finite-band matrix between K\"othe sequence spaces, the same argument applies. The identities \(Q_{N+r}FP_N=0\) and \(P_NFQ_{N+s}=0\) give \(\lim_N\|FQ_N\|=\lim_N\|Q_NF\|\) for the input and output tails. In particular, \(\essnorm{F}=\lim_N\|FQ_N\|\) in Theorem~\ref{thm:mo-band}~\textnormal{(iii)}. The quantities \(\nu_{-1}(N)\) and \(\nu_1(N)\) compare \(\varphi_n\) with \(\varphi_{n+1}\). Example~\ref{ex:alternating-shift} and Counterexample~\ref{cex:noncompact} show that they cannot be replaced by upper limits of the coefficients.

For scalar bilateral band operators, Hagger, Lindner and Seidel~\cite{Hagger2016} identify the common tail limit with the usual essential norm for \(1\le p\le\infty\). For a finite band between different sequence spaces, the essential norm can be smaller than the common tail limit (Example~\ref{ex:target-hypothesis}).
\end{remark}

\subsection{Tridiagonal and supremum-space applications}

Taking \(r=s=1\) in Theorem~\ref{thm:supremum}~\textnormal{(A)} gives the following tridiagonal criterion. For generators \(\varphi_n(t)=\varphi(v_nt)\) with \(\varphi\) satisfying global \(\Delta_2\), it recovers the criterion of Ramos-Fern\'andez, Ramos-Salas and Salas-Brown~\cite{Ramos2025}. For general generators the shifted lower diagonal must be kept in its output coordinates.

\begin{corollary}\label{cor:tridiagonal}
Let \(\Phi\) be a Musielak--Orlicz function, let \(T\) be the tridiagonal matrix of Section~\ref{sec:band}, and let \(v_n>0\). Write \(u^{(0)}=(a_n/v_n)_{n\ge1}\), \(u^{(-1)}=(0,b_1/v_1,b_2/v_2,\ldots)\) and \(u^{(1)}=(c_n/v_{n+1})_{n\ge1}\).
\begin{enumerate}
\item The operator \(T:\ell_\infty(v)\to\ell_\Phi\) is bounded exactly when all three scaled diagonals belong to \(\ell_\Phi\). In that case \(\max_j\|u^{(j)}\|_\Phi\le\|T\|\le\sum_j\|u^{(j)}\|_\Phi\), where \(j=-1,0,1\).
\item The operator \(T\) is compact if and only if all three sequences belong to \(h_\Phi\).
\item If \(\Phi\in\delta_2\), then boundedness and compactness of \(T\) are equivalent.
\end{enumerate}
\end{corollary}

\begin{remark}
For \(v_n=1\), the three membership conditions are \(a\in\ell_\Phi\), \((0,b_1,b_2,\ldots)\in\ell_\Phi\), and \(c\in\ell_\Phi\). Since \(\varphi_n\) may depend on \(n\), the middle condition cannot automatically be replaced by \(b\in\ell_\Phi\).
\end{remark}

The following formula specializes the bilateral tail formula of Hagger, Lindner and Seidel~\cite{Hagger2016} via the isometry \(x\mapsto(v_nx_n)_n\) and zero extension from \(\N\) to \(\mathbb Z\). The real and complex essential norms agree here: complexification on scalar \(\ell_\infty\) preserves the norm and compactness, and a complex compact approximant restricts, after taking real parts, to a real one.

\begin{corollary}\label{thm:infty}
Let \(v\) be a positive weight, let \(F\) be a finite-band matrix, and, for \(k\ge1\), put
\(\varrho_k=\sum_{\substack{j\in J_{r,s}\\k+j\ge1}}|t_k^{(j)}|\frac{v_k}{v_{k+j}}\).
Then
\begin{enumerate}
\item The matrix defines a bounded operator \(F:\ell_\infty(v)\to\ell_\infty(v)\) if and only if \(\sup_k\varrho_k<\infty\).
\item If \(F\) is bounded, then
\(\|F\|_{\ell_\infty(v)\to\ell_\infty(v)}=\sup_k\varrho_k\) and
\(\essnorm{F}^{\ell_\infty(v)\to\ell_\infty(v)}=\limsup_{k\to\infty}\varrho_k\).
\item The operator \(F\) is compact if and only if \(|t_k^{(j)}|v_k/v_{k+j}\to0\) as \(k\to\infty\), for every \(j\in J_{r,s}\).
\item For the tridiagonal operator \(T\),
\(\varrho_k=|b_{k-1}|\frac{v_k}{v_{k-1}}+|a_k|+|c_k|\frac{v_k}{v_{k+1}}\),
with the first term omitted for \(k=1\), and compactness is equivalent to these three scaled diagonals tending to zero.
\end{enumerate}
\end{corollary}

\subsection{Tridiagonal operators with alternating powers}\label{sec:alternating}

Fix \(1\le p<q<\infty\) and let \(X_{p,q}=\ell_\Phi\), where \(\varphi_{2k-1}(t)=|t|^p\) and \(\varphi_{2k}(t)=|t|^q\). We equip \(X_{p,q}\) with its original Luxemburg norm throughout. If \(x^{\mathrm o}=(x_{2k-1})_{k\ge1}\) and \(x^{\mathrm e}=(x_{2k})_{k\ge1}\), then \(x\in X_{p,q}\) if and only if \(x^{\mathrm o}\in\ell_p\) and \(x^{\mathrm e}\in\ell_q\), and
\begin{equation}\label{eq:alternating-luxemburg}
\|x\|_{p,q}
=\inf\left\{\lambda>0:
\frac{\|x^{\mathrm o}\|_p^p}{\lambda^p}
+\frac{\|x^{\mathrm e}\|_q^q}{\lambda^q}\le1\right\}.
\end{equation}

\noindent\hspace*{\bodyparindent}Thus the odd and even coordinate subspaces are isometric to \(\ell_p\) and \(\ell_q\), respectively. The coordinate restrictions onto these subspaces are contractions. The Musielak--Orlicz function \(\Phi=(\varphi_n)_n\) satisfies \(\varphi_n(2t)\le2^q\varphi_n(t)\) for every \(n\) and \(t\), so \(\Phi\in\delta_2\).

Consider the tridiagonal matrix \(T\). Its first row gives \((Tx)_1=a_1x_1+c_1x_2\), and \((Tx)_n=b_{n-1}x_{n-1}+a_nx_n+c_nx_{n+1}\) for \(n\ge2\).

Write \(a^{\mathrm o}=(a_{2k-1})_k\), \(a^{\mathrm e}=(a_{2k})_k\), and similarly define \(b^{\mathrm o},b^{\mathrm e},c^{\mathrm o},c^{\mathrm e}\). For odd outputs, \((Tx)_{2k-1}=b_{2k-2}x_{2k-2}+a_{2k-1}x_{2k-1}+c_{2k-1}x_{2k}\), with the first term omitted for \(k=1\). For even outputs, \((Tx)_{2k}=b_{2k-1}x_{2k-1}+a_{2k}x_{2k}+c_{2k}x_{2k+1}\). The parity of a coefficient of \(b\) is the parity of its input coordinate, whereas the parity of a coefficient of \(c\) is the parity of its output coordinate.

\begin{corollary}\label{thm:alternating-tridiagonal}
Let \(1\le p<q<\infty\), and let \(T\) be the tridiagonal matrix acting on \(X_{p,q}\). All norms are computed using the Luxemburg norm~\eqref{eq:alternating-luxemburg} on \(X_{p,q}\). Then
\begin{enumerate}
\item The operator \(T:X_{p,q}\to X_{p,q}\) is bounded if and only if \(a,b^{\mathrm o},c^{\mathrm e}\in\ell_\infty\) and \(b^{\mathrm e},c^{\mathrm o}\in\ell_{r_{p,q}}\).

Let \(\mathcal N\) be the largest of the five coefficient norms below. Then
\begin{equation}\label{eq:alternating-norm-bounds}
\mathcal N\le\|T\|
\le\|a\|_\infty+\|b^{\mathrm o}\|_\infty
+\|b^{\mathrm e}\|_{r_{p,q}}
+\|c^{\mathrm o}\|_{r_{p,q}}+\|c^{\mathrm e}\|_\infty.
\end{equation}
\item The operator \(T\) is compact if and only if \(a,b^{\mathrm o},c^{\mathrm e}\in c_0\) and \(b^{\mathrm e},c^{\mathrm o}\in\ell_{r_{p,q}}\).

Equivalently, among bounded operators of this form, compactness holds precisely when \(a,b,c\in c_0\).
\item Suppose \(T\) is bounded. With the coefficient upper limits \(a^*,b^*,c^*\) defined in the preliminaries, the three individual diagonals satisfy \(\essnorm{D_0}=a^*\), \(\essnorm{D_{-1}}=b^*\) and \(\essnorm{D_1}=c^*\).

Consequently, \(\max\{a^*,b^*,c^*\}\le\essnorm{T}\le a^*+b^*+c^*\).
\end{enumerate}
\end{corollary}

\begin{proof}
Let \(P_{\mathrm o}\) and \(P_{\mathrm e}\) denote the projections onto the odd and even coordinates. They are contractions, and their ranges are isometric to \(\ell_p\) and \(\ell_q\), respectively. As in Section~\ref{sec:band}, \(D_0x=(a_nx_n)_n\), \((D_{-1}x)_n=b_{n-1}x_{n-1}\), with its first coordinate zero, and \((D_1x)_n=c_nx_{n+1}\). Write \(B_{\mathrm o}=P_{\mathrm e}D_{-1}P_{\mathrm o}\), \(B_{\mathrm e}=P_{\mathrm o}D_{-1}P_{\mathrm e}\), \(C_{\mathrm o}=P_{\mathrm o}D_1P_{\mathrm e}\) and \(C_{\mathrm e}=P_{\mathrm e}D_1P_{\mathrm o}\). Then \(D_{-1}=B_{\mathrm o}+B_{\mathrm e}\), \(D_1=C_{\mathrm o}+C_{\mathrm e}\) and \(T=D_0+D_{-1}+D_1\). Under~\eqref{eq:alternating-luxemburg}, the maps from \(\ell_p\) to \(\ell_q\) are \(B_{\mathrm o}\alpha=(b_{2k-1}\alpha_k)_{k\ge1}\) and \(C_{\mathrm e}\alpha=(c_{2k}\alpha_{k+1})_{k\ge1}\). The reverse maps are \(B_{\mathrm e}\beta=(0,b_2\beta_1,b_4\beta_2,\ldots)\) and \(C_{\mathrm o}\beta=(c_{2k-1}\beta_k)_{k\ge1}\).

The initial zero in \(B_{\mathrm e}\) does not change its norm. For \(C_{\mathrm e}\), deleting the first input coordinate is a contraction with an isometric right inverse obtained by inserting an initial zero. Thus its norm and compactness reduce to those of the corresponding multiplier, by the same factorization argument as in Lemma~\ref{lem:reindexing}. Table~\ref{tab:components} summarizes the five cases. The four off-diagonal rows follow from Lemma~\ref{lem:power-multipliers}.

\begin{table}[htbp]
\caption{Boundedness, operator norms and compactness of the five components of \(T\) on \(X_{p,q}\).}
\label{tab:components}
\centering
\footnotesize
\renewcommand{\arraystretch}{1.25}
\begin{tabular*}{\linewidth}{@{\extracolsep{\fill}}lccc@{}}
\hline
\textbf{Operator} & \textbf{Boundedness condition} & \textbf{Operator norm} & \textbf{Compactness condition}\\
\hline
\(D_0\) & \(a\in\ell_\infty\) & \(\|a\|_\infty\) & \(a\in c_0\)\\
\(B_{\mathrm o}\) & \(b^{\mathrm o}\in\ell_\infty\) & \(\|b^{\mathrm o}\|_\infty\) & \(b^{\mathrm o}\in c_0\)\\
\(B_{\mathrm e}\) & \(b^{\mathrm e}\in\ell_{r_{p,q}}\) & \(\|b^{\mathrm e}\|_{r_{p,q}}\) & \(b^{\mathrm e}\in\ell_{r_{p,q}}\)\\
\(C_{\mathrm o}\) & \(c^{\mathrm o}\in\ell_{r_{p,q}}\) & \(\|c^{\mathrm o}\|_{r_{p,q}}\) & \(c^{\mathrm o}\in\ell_{r_{p,q}}\)\\
\(C_{\mathrm e}\) & \(c^{\mathrm e}\in\ell_\infty\) & \(\|c^{\mathrm e}\|_\infty\) & \(c^{\mathrm e}\in c_0\)\\
\hline
\end{tabular*}
\end{table}

The row for \(D_0\) follows instead from the ideal property, \(\|e_n\|_{p,q}=1\), and \(\|Q_ND_0\|=\sup_{n>N}|a_n|\), by Lemma~\ref{cor:operator-tails}~\textnormal{(i)}.

If \(T\) is bounded, Lemma~\ref{lem:diagonals} gives \(\|D_j\|\le\|T\|\) for \(j=-1,0,1\). Composition with the parity projections shows that each of the four additional operators has norm at most \(\|T\|\). Table~\ref{tab:components} therefore gives the necessary boundedness conditions and the lower bound in~\eqref{eq:alternating-norm-bounds}. Conversely, the five conditions make all five operators bounded. Summing their norms proves sufficiency and the upper bound.

The same extraction argument preserves compactness. Hence \(T\) is compact if and only if all five component operators are compact. Table~\ref{tab:components} gives the stated compactness criterion. Since \(\ell_{r_{p,q}}\subseteq c_0\), this is equivalent to \(a,b,c\in c_0\) once boundedness has already been established.

For~\textnormal{(iii)}, boundedness gives \(b^{\mathrm e},c^{\mathrm o}\in\ell_{r_{p,q}}\subset c_0\), so \(b^*=\limsup_k|b_{2k-1}|\) and \(c^*=\limsup_k|c_{2k}|\). Since \(\Phi\in\delta_2\), Lemma~\ref{cor:operator-tails}~\textnormal{(ii)} applies to operators into \(X_{p,q}\). With \(\|Q_ND_0\|=\sup_{n>N}|a_n|\), it gives \(\essnorm{D_0}=a^*\). The coordinate identifications and the contraction--isometry factorizations used above preserve essential norms, by Proposition~\ref{prop:compact-ideal}~\textnormal{(iii)}, as in Lemma~\ref{lem:reindexing}. Thus Lemma~\ref{lem:power-multipliers}~\textnormal{(i)(a)} gives \(\essnorm{B_{\mathrm o}}=b^*\) and \(\essnorm{C_{\mathrm e}}=c^*\). Since \(B_{\mathrm e}\) and \(C_{\mathrm o}\) are compact,
\(\essnorm{D_{-1}}=\essnorm{B_{\mathrm o}}=b^*\) and \(\essnorm{D_1}=\essnorm{C_{\mathrm e}}=c^*\).

Applying Lemma~\ref{lem:diagonals}~\textnormal{(ii)} to the three matrix diagonals gives the claimed two-sided estimate.
\end{proof}

\begin{remark}
The boundedness conditions in part~\textnormal{(i)} express the two different directions between the parity subspaces. The coefficients \(b^{\mathrm e}\) and \(c^{\mathrm o}\) carry \(\ell_q\) into \(\ell_p\), so boundedness requires \(\ell_{r_{p,q}}\)-summability and already implies compactness of those components. The coefficients \(b^{\mathrm o}\) and \(c^{\mathrm e}\) carry \(\ell_p\) into \(\ell_q\), so boundedness requires only \(\ell_\infty\). Accordingly, the latter two components, together with the main diagonal, are the only contributions to the essential norm in Corollary~\ref{thm:alternating-tridiagonal}~\textnormal{(iii)}. These are two-sided bounds for the whole operator, and equality with either bound is a separate question.
\end{remark}

\section{Comparison with earlier results}\label{sec:related}

The right shift illustrates why the space matters even for a single off-diagonal. On \(\ell_p\) the shift is an isometry, while on the space with alternating powers in Example~\ref{ex:alternating-shift} it is unbounded. In both cases its only nonzero diagonal has constant coefficient one and all coordinate vectors have norm one. The difference lies in the pair of spaces on which the reindexed diagonal acts.

\subsection{From one multiplier to a finite band}\label{sec:one-multiplier}

For a K\"othe sequence space \(X\) and \(d\in\ell_\infty\), the essential norm of the diagonal self-map is given by \(\essnorm{M_d}^{X\to X}=\limsup_n |d_n|\).

Ramos-Fern\'andez and Salas-Brown~\cite{RamosSalas2017} characterized compactness of diagonal self-maps of K\"othe sequence spaces by \(d\in c_0\). They obtained this formula for Orlicz sequence spaces in~\cite{RamosSalas2020}. Castillo, Chaparro and Chaparro~\cite{Castillo2025} treated weighted power sequence spaces. Ramos-Fern\'andez, Rivera-Sarmiento and Salas-Brown~\cite{Rivera2024} proved the same formula for K\"othe sequence spaces with order-continuous norm when the canonical vectors form a Schauder basis of \(X'\). Schep's theorem for central operators on complex atomic Banach lattices~\cite{Schep2023} gives the corresponding formula without these two assumptions.

For real scalars, truncating \(d\) gives the upper bound. For \(0<\alpha<\limsup_n|d_n|\), the vectors \(e_n\) with \(|d_n|>\alpha\) span an infinite-dimensional subspace on which \(\|M_dx\|_X\ge\alpha\|x\|_X\). Every compact \(K\) takes arbitrarily small values in norm on its unit sphere, so \(\|M_d-K\|\ge\alpha\).

For different spaces the multiplier norm depends on both generators. Djakov and Ramanujan~\cite{DjakovRamanujan2000} described the multipliers between two Orlicz sequence spaces. Le\'snik and Tomaszewski~\cite{LesnikTomaszewski2021} identified multiplier spaces for Musielak--Orlicz functions by a generalized Legendre transform. Their full-support hypothesis holds here because \(e_n\in X_j\) for every \(n\in I_j\). The identification gives equality of sets with equivalent norms. For exact numerical values we always use the operator norm of the multiplier.

Kiwerski and Tomaszewski~\cite{KiwerskiTomaszewski} study essential norms of multipliers between different K\"othe spaces. We also refer to the formulation in their preprint~\cite{KiwerskiTomaszewski} (version~5).

\begin{theorem}[{Kiwerski and Tomaszewski~\cite{KiwerskiTomaszewski}}]
	Let \(X,Y\) be K\"othe sequence spaces with the Fatou property and let \(d\in\mathcal M(X,Y)\). If \(X\) is reflexive or \(Y\) is separable, then \(\essnorm{M_d}=\lim_N\|d_{>N}\|_{\mathcal M(X,Y)}\). In particular, \(M_d\) is compact if and only if \(d\) belongs to the closure of \(c_{00}\) in \(\mathcal M(X,Y)\).
\end{theorem}

When \(\Psi\in\delta_2\), each \(Y_j\) is separable, so this gives the single-multiplier formula in Theorem~\ref{thm:mo-band}~\textnormal{(iii)}. The compactness question has a longer history. Djakov and Ramanujan~\cite{DjakovRamanujan2000} asked whether compact multipliers between Orlicz sequence spaces are norm limits of finitely supported multipliers. Kiwerski and Tomaszewski~\cite{KiwerskiTomaszewski} discuss the question and state the approximation result for rearrangement-invariant sequence spaces. They also relate compactness of Musielak--Orlicz and Nakano multipliers to the order-continuous part of the multiplier space~\cite{KiwerskiTomaszewski}. For the local doubling criterion for points of order continuity see Kolwicz and Panfil~\cite{KolwiczPanfil2012}.

The difficulty for a matrix is to recover each summand from the sum. For tridiagonal matrices, Ramos-Fern\'andez, Ramos-Salas and Salas-Brown~\cite{Ramos2025} use three test sequences supported on residue classes modulo three. Lemma~\ref{lem:diagonals} uses residue classes modulo \(r+s+1\) to construct a contractive average on operators. This average preserves compactness on the entire domain. Lemma~\ref{thm:tail} then gives the approximation criterion for every diagonal, even when the source is nonreflexive and the target nonseparable. In particular, the one-diagonal argument works for arbitrary K\"othe sequence spaces, independently of any formula for the essential norm.

\subsection{Pointwise convergence, compactness and the essential norm}\label{sec:pointwise-comparison}

A linear operator is pointwise continuous if it sends every coordinatewise null sequence to a coordinatewise null sequence~\cite{Quevedo2026}. A matrix with finitely supported rows has this property whenever it defines an operator between the spaces in question.

\begin{theorem}[{Quevedo-Enciso, Ramos-Fern\'andez and Salas-Brown~\cite{Quevedo2026}}]
	Let \(X\) be a K\"othe sequence space with the Fatou property. A bounded pointwise continuous operator \(K:X\to X\) is compact if and only if \(\|Kx^{(m)}\|_X\to0\) for every bounded sequence \((x^{(m)})\) in \(X\) converging coordinatewise to zero.
\end{theorem}

The same qualitative test follows for a bounded pointwise continuous map \(F:X\to Y\) when both spaces have the Fatou property. Interlace their coordinates to realize \(Z=X\oplus_\infty Y\) as a K\"othe sequence space with the Fatou property. The self-map \(A(x,y)=(0,Fx)\) of \(Z\) is pointwise continuous and is compact exactly when \(F\) is compact. Applying the quoted criterion to \(A\) gives the assertion for \(F\), since \(\|A(x,y)\|_Z=\|Fx\|_Y\). For finite bands the following result removes both Fatou assumptions from this test and identifies its quantitative form with the output tail limit.

\begin{proposition}\label{prop:comparison-tails}
Let \(F:X\to Y\) be a bounded finite-band operator between K\"othe sequence spaces and put \(L(F)=\lim_N\|Q_NF\|\). Then
\begin{equation}\label{eq:comparison-pointwise}
L(F)=\sup\bigl\{\limsup_m\|Fx^{(m)}\|_Y:
 x^{(m)}\in B_X,\ x^{(m)}_k\to0\ \text{for every }k\in\N\bigr\}.
\end{equation}

\noindent\hspace*{\bodyparindent}In particular, \(F\) is compact if and only if the right-hand side vanishes. If \(X\) is reflexive, then \(\essnorm{F}=L(F)\). If \(Y\) has the Fatou property, then \(\tfrac12L(F)\le\essnorm{F}\le L(F)\).

Both constants are optimal, even for one diagonal between Musielak--Orlicz sequence spaces.
\end{proposition}

\begin{proof}
For each sequence in~\eqref{eq:comparison-pointwise} and each fixed \(N\), the finite support of the first \(N\) rows gives \(\|P_NFx^{(m)}\|_Y\to0\). Thus \(\limsup_m\|Fx^{(m)}\|_Y\le\|Q_NF\|\). Taking the infimum over \(N\) gives the upper bound in~\eqref{eq:comparison-pointwise}.

For the reverse inequality, fix \(N>r\) and choose \(x^{(N)}\in B_X\) with \(\|Q_NFx^{(N)}\|_Y>\|Q_NF\|-1/N\). Put \(z^{(N)}=Q_{N-r}x^{(N)}\). Since \(Q_NF=Q_NFQ_{N-r}\), the vectors \(z^{(N)}\) belong to \(B_X\), converge coordinatewise to zero and satisfy \(\|Fz^{(N)}\|_Y>\|Q_NF\|-1/N\). This proves~\eqref{eq:comparison-pointwise}. Lemma~\ref{thm:tail} gives the compactness assertion.

The finite-rank approximants \(P_NF\) give \(\essnorm{F}\le L(F)\). If \(X\) is reflexive, weak compactness of \(B_X\) and continuity of the coordinate functionals imply \(z^{(N)}\rightharpoonup0\), since zero is the only possible weak cluster point. Hence \(\|Kz^{(N)}\|_Y\to0\) for every compact \(K:X\to Y\), which gives \(\|F-K\|\ge L(F)\).

Suppose now that \(Y\) has the Fatou property and \(0<\alpha<L(F)\). Choose \(N_1\) large enough that \(\|Fz^{(N)}\|_Y>\alpha\) for \(N\ge N_1\). Having chosen \(N_i\), use the Fatou property to find \(M_i\) with \(\|P_{M_i}Fz^{(N_i)}\|_Y>\alpha\), and choose \(N_{i+1}>\max\{N_i,M_i+r+s\}\). Write \(z_i=z^{(N_i)}\). For \(l>i\) the band restriction gives \(P_{M_i}Fz_l=0\). For compact \(K:X\to Y\), put \(d_{il}=\|Kz_i-Kz_l\|_Y\). Contractivity gives \(\alpha<\|P_{M_i}F(z_i-z_l)\|_Y\le2\|F-K\|+d_{il}\). Passing to a subsequence on which \((Kz_i)\) converges and then letting \(\alpha\uparrow L(F)\) gives the lower bound. If \(L(F)=0\), both bounds are immediate.

The identity on \(\ell_2\) has essential norm and tail limit one by Proposition~\ref{prop:standard-tails}. For the lower constant, the inclusion \(J:\ell_1\to\ell_\Psi\) with \(\psi_n(t)=|t|^{n+1}\) has \(L(J)=1\) and \(\essnorm{J}=1/2\). The upper estimate for this inclusion is proved in Example~\ref{ex:target-hypothesis}, where the lower inequality just proved gives equality.
\end{proof}

Example~\ref{ex:target-hypothesis} addresses the question raised in~\cite{KiwerskiTomaszewski} about weakening the hypotheses of the multiplier formula. The source \(\ell_1\) is nonreflexive. The target \(\ell_\Psi\) contains all indicator sequences, since \(\sum_n2^{-(n+1)}<\infty\), and any two distinct indicators have distance at least one. Thus \(\ell_\Psi\) is nonseparable. Both spaces have the Fatou property, yet the multiplier tail limit is twice the essential norm. The Fatou property alone therefore does not suffice for the equality in~\cite{KiwerskiTomaszewski}.

There is also a distinction concerning rearrangement invariance, meaning that equimeasurable absolute values give the same membership and norm. In the sequence case equimeasurability means equality of the numbers of entries exceeding each positive threshold in modulus. Version~5 of the preprint~\cite{KiwerskiTomaszewski} also asserts equality of the essential norm and the multiplier tail limit for a rearrangement-invariant target. For the inclusion \(\ell_1\to\ell_\infty\) the target is rearrangement invariant and every multiplier tail has norm one, whereas Example~\ref{rem:half} gives essential norm \(1/2\). Thus rearrangement invariance of the target alone does not ensure the equality stated in that version. The preceding result under reflexivity or separability is unaffected.

For every bounded finite-band matrix \(F:\ell_\Phi\to\ell_\Psi\), Theorem~\ref{thm:mo-band}~\textnormal{(i)} and Proposition~\ref{prop:comparison-tails} give \(\tfrac12\max_j\mu_j\le\essnorm{F}\le\sum_j\mu_j\), where \(j\in J_{r,s}\). The lower factor improves to one if \(\Psi\in\delta_2\) by Theorem~\ref{thm:mo-band}~\textnormal{(iii)}, or if \(\ell_\Phi\) is reflexive by Proposition~\ref{prop:comparison-tails}.

\subsection{Tridiagonal matrices and weights in the modular}

The position of the weight matters in comparing our results with those of Ramos-Fern\'andez, Ramos-Salas and Salas-Brown~\cite{Ramos2025}. We first use the convention of~\cite{Ramos2025}, which agrees with ours. The modular of \(\ell_\varphi(\omega)\) is \(\sum_n\omega_n\varphi(x_n)\). We write \(A\asymp B\) if each quantity is bounded by a constant multiple of the other, with constants independent of the matrix coefficients.

\begin{theorem}[{Ramos-Fern\'andez, Ramos-Salas and Salas-Brown~\cite{Ramos2025}}]
	Let \(\omega\) be a weight such that \(1\le\omega_n/\omega_{n+1}\le2\) for all \(n\). The tridiagonal matrix \(T\) is bounded on \(\ell_\varphi(\omega)\) if and only if \(a,b,c\in\ell_\infty\). If, in addition, \(\varphi\) satisfies the global \(\Delta_2\) condition and \(T\) is bounded, then \(\essnorm{T}\asymp a^*+b^*+c^*\).
\end{theorem}

Corollary~\ref{cor:external-multiplier} allows independent weights, different generators and any finite bandwidth. In the preceding tridiagonal setting we can also remove the doubling assumption from the essential-norm estimate.

\begin{corollary}\label{cor:ratio}
Let \(1\le\omega_n/\omega_{n+1}\le2\) for all \(n\). For every Orlicz function \(\varphi\) and bounded tridiagonal matrix \(T\) on \(\ell_\varphi(\omega)\), one has \(\max\{a^*,b^*/2,c^*\}\le\essnorm{T}\le a^*+b^*+2c^*\).
\end{corollary}

\begin{proof}
The right and left shifts satisfy \(\|R\|\le1\) and \(\|L\|\le2\). Indeed, a unit-ball vector \(x\) satisfies \(\sum_{n\ge1}\omega_{n+1}\varphi(x_n)\le1\). Convexity gives \(\sum_{n\ge1}\omega_n\varphi(x_{n+1}/2)\le\sum_{n\ge1}\omega_{n+1}\varphi(x_{n+1})\le1\). By Lemma~\ref{lem:diagonals}, \(M_a,RM_b,M_cL\) are bounded. Since \(LR=I\), we have \(M_b=L(RM_b)\) and \(M_c=(M_cL)R\). In particular all three multipliers are bounded, so their coefficient sequences are bounded by testing on normalized coordinate vectors. Conversely, bounded coefficients give boundedness of \(T\) by the shift estimates. Applying Proposition~\ref{prop:compact-ideal}~\textnormal{(iii)} to these factorizations and using the diagonal formula of Section~\ref{sec:one-multiplier} gives \(\essnorm{M_a}=a^*\), \(b^*/2\le\essnorm{RM_b}\le b^*\) and \(c^*\le\essnorm{M_cL}\le2c^*\). Now Lemma~\ref{lem:diagonals}~\textnormal{(ii)} gives the asserted bounds.
\end{proof}

This proof also avoids any assumption of weak convergence of the normalized coordinates. Counterexample~\ref{cex:not-weakly-null} explains why this matters even for one globally doubling \(N\)-function.

For arbitrary weights, Corollary~\ref{cor:external-multiplier}~\textnormal{(ii)} tests compactness by \(m_j(N)\to0\) on each diagonal, without any doubling assumption. For example, when \(\varphi(t)=\psi(t)=|t|^p\), \(1\le p<\infty\), testing one coordinate and summing the resulting inequalities give
\begin{equation}\label{eq:comparison-weight}
m_j(N)=\sup_{\substack{n\in I_j\\n>N}}
 |t_n^{(j)}|\left(\frac{\omega'_n}{\omega_{n+j}}\right)^{1/p}.
\end{equation}

\noindent\hspace*{\bodyparindent}Taking \(p=2\), \(\omega'=\omega\) and \(r=s=1\) gives \(\|e_n\|=\sqrt{\omega_n}\) (the parameter \(\beta_n\) in~\cite{Caicedo2023}) and recovers the three weighted coefficient tests and the essential-norm comparison of Caicedo, Ramos-Fern\'andez and Salas-Brown~\cite{Caicedo2023}. With unit weights, \(1\le p<\infty\) and \(c=0\), we obtain the compactness criterion \(a,b\in c_0\) for the generalized difference operator on \(\ell_p\) in El-Shabrawy~\cite{ElShabrawy2022}.

For \(1<p<\infty\), El-Shabrawy attributes this criterion to Patra, Birbonshi and Srivastava~\cite{Patra2019}.

To see why the ratios cannot simply be omitted, take \(\omega'=\omega\), \(\omega_{2k-1}=1\), \(\omega_{2k}=k^p\) and \(T=RM_b\). If \(b_{2k-1}=1/k\) and \(b_{2k}=0\), then \(b\in c_0\), yet~\eqref{eq:comparison-weight} gives \(m_{-1}(N)=1\) for every \(N\), so \(\essnorm{T}=1\). On the same space, taking \(b_{2k-1}=0\) and \(b_{2k}=1\) gives weighted coefficients \(1/k\) on the nonzero entries. Now \(T\) is compact although \(b\notin c_0\). Thus decay of the unweighted coefficients is neither sufficient nor necessary for compactness when adjacent weights are unrestricted.

\subsection{Weights in the argument and weighted supremum spaces}

Write \(E_\varphi(v)=\{x:(v_nx_n)_n\in\ell_\varphi\}\) with norm \(\|x\|_{E_\varphi(v)}=\|(v_nx_n)_n\|_\varphi\). This is the space used in~\cite{Ramos2025}. Its coordinate generators are \(\varphi_n(t)=\varphi(v_nt)\). In the power case \(E_\varphi(v)=\ell_\varphi((v_n^p)_n)\). For \(T\), put \(A_n=|a_n|\), \(B_n=|b_n|v_{n+1}/v_n\) and \(C_n=|c_n|v_n/v_{n+1}\).

\begin{theorem}[{Ramos-Fern\'andez, Ramos-Salas and Salas-Brown~\cite{Ramos2025}}]
	For each of the mappings \(T:E_\varphi(v)\to E_\varphi(v)\), \(T:E_\varphi(v)\to\ell_\infty(v)\) and \(T:\ell_\infty(v)\to\ell_\infty(v)\), boundedness is equivalent to \(A,B,C\in\ell_\infty\). Under global \(\Delta_2\), the three essential norms are comparable to \(\limsup_n A_n+\limsup_n B_n+\limsup_n C_n\). In the reverse mixed direction, \(T:\ell_\infty(v)\to E_\varphi(v)\) is bounded if and only if \(A,B,C\in\ell_\varphi\). Under global \(\Delta_2\), boundedness in this direction implies compactness.
\end{theorem}

For a general band put \(d_n^{(j)}=t_n^{(j)}v_n/v_{n+j}\) on \(I_j\), and set \(d_n^{(j)}=0\) elsewhere. Conjugation by \(x\mapsto(v_nx_n)_n\) gives precisely these coefficients. For \(r=s=1\) their moduli are \(A_n,B_{n-1},C_n\), with the first lower entry omitted. We compare the four mappings separately.

\begin{enumerate}
\item On \(E_\varphi(v)\), reindexing after conjugation gives a multiplier on the ordinary Orlicz space for each \(j\). By the diagonal formula of Section~\ref{sec:one-multiplier} and Lemma~\ref{lem:reindexing}, \(\essnorm{D_j}=\limsup_n|d_n^{(j)}|\). Lemma~\ref{lem:diagonals} bounds \(\essnorm{F}\) between the maximum and the sum of these numbers. This argument works for every finite bandwidth without a doubling condition on \(\varphi\).

\item From \(E_\varphi(v)\) to \(\ell_\infty(v)\), one has \(\delta_n=v_n/\varphi^{-1}(1)\), so \(\tau_n^{(j)}=\varphi^{-1}(1)|d_n^{(j)}|\). Theorem~\ref{thm:supremum}~\textnormal{(B)} gives compactness exactly when every \(d^{(j)}\in c_0\), without doubling. Here \(L(F)=H\), so Proposition~\ref{prop:comparison-tails} gives \(H/2\le\essnorm{F}\le H\). The upper bound is attained if \(\widehat e_n\rightharpoonup0\). The target also matters. The inclusions of \(\ell_1\) into \(c_0\) and \(\ell_\infty\) have essential norms \(1\) and \(1/2\), respectively, although \(H=1\) for both (Example~\ref{rem:half}).

\item On \(\ell_\infty(v)\), Corollary~\ref{thm:infty} gives the exact value \(\essnorm{F}=\limsup_n\sum_j|d_n^{(j)}|\). Taking the sum before the upper limit retains information lost by separate upper limits. For \(v_n=1\), both \(x\mapsto(x_n+x_{n+1})_n\) and the matrix taking \(x_n\) in odd rows and \(x_{n+1}\) in even rows have two diagonals of essential norm one. The full essential norms are \(2\) and \(1\), respectively.

\item From \(\ell_\infty(v)\) to \(E_\varphi(v)\), Theorem~\ref{thm:supremum}~\textnormal{(A)} requires \(d^{(j)}\in\ell_\varphi\) for boundedness and \(d^{(j)}\in h_\varphi\) for compactness, where \(h_\varphi\) is the heart of \(\ell_\varphi\). The local condition \(\Delta_2(0)\) suffices for these tests to coincide, since it implies \((\varphi,\varphi,\ldots)\in\delta_2\) in Proposition~\ref{thm:heart}. For arbitrary coordinate generators the corresponding tests are \(u^{(j)}\in\ell_\Phi\) and \(u^{(j)}\in h_\Phi\). Example~\ref{ex:no-delta2} separates them even for the identity matrix.
\end{enumerate}

Counterexample~\ref{cex:noncompact} shows where the three-way comparison fails. Here \(v_n=\delta_n=1\) and both the generators and their complementary functions satisfy uniform doubling. The shift has essential norm one on \(\ell_\Phi\), yet it is compact both from \(\ell_\Phi\) to \(\ell_\infty\) and on \(\ell_\infty\).

\subsection{Weighted composition operators and the limits of coordinate tests}

For a map \(\sigma:\N\to\N\), write \((W_{u,\sigma}x)_n=u_nx_{\sigma(n)}\). Each \(D_j\) has this form with \(\sigma(n)=n+j\) and \(u_n=t_n^{(j)}\) on \(I_j\). Elsewhere take \(u_n=0\) and \(\sigma(n)=1\). The cited results on weighted composition operators allow arbitrary maps \(\sigma\), including maps with unbounded displacement. A single \(W_{u,\sigma}\) is a finite band precisely when \(|\sigma(n)-n|\) is bounded on \(\supp u\). For a related essential-norm problem on spaces of analytic functions, see Stevi\'c~\cite{Stevic2017}.

Carpintero, Ramos-Fern\'andez and Sanabria~\cite{Carpintero2022} characterized compactness of bounded weighted composition operators between two weighted supremum spaces by a pointwise test and, equivalently, by decay on normalized coordinate vectors. For a fixed offset \(j\) and a common weight \(v\), the latter condition reads \(|d_n^{(j)}|\to0\). Corollary~\ref{thm:infty} gives the exact essential norm for the sum of any finite number of such diagonals.

\begin{theorem}[{Cardona-Gutierrez, Ramos-Fern\'andez and Vacca-Gonz\'alez~\cite{Cardona2025}}]
	Let \(X,Y\) be weighted \(\ell_p\) spaces with the same exponent \(1\le p<\infty\), and put \(\xi_n=e_n/\|e_n\|_X\). If \(W_1,W_2:X\to Y\) are bounded weighted composition operators, then \(W_1-W_2\) is compact if and only if \(\|(W_1-W_2)\xi_n\|_Y\to0\). For a single operator, \(\essnorm{W_1}=\limsup_n\|W_1\xi_n\|_Y\).
\end{theorem}

In the convention of~\cite{Cardona2025}, a weight \(v\) acts on the coordinates before the power is taken, so the corresponding modular weight here is \((v_n^p)_n\). For distinct fixed offsets the difference is a two-diagonal matrix. Formula~\eqref{eq:comparison-weight} explains why the normalized coordinate test works for any finite number of offsets at a common power. Indeed, \(\|F\xi_n\|_Y\) is the \(\ell_p\) norm of the weighted entries of column \(n\) in~\eqref{eq:comparison-weight}. There are at most \(r+s+1\) such entries. Hence the column norms tend to zero exactly when all the weighted diagonals tend to zero.

For varying powers the failure already occurs on one diagonal. In Counterexample~\ref{cex:noncompact}, \(\|T\widehat e_n\|_\Phi\to0\), yet the normalized vectors \(u^{(k)}\) supported on successive blocks satisfy \(\|Tu^{(k)}\|_\Phi=1\). On the \(k\)-th block the factor \(2^{-k}\) in the coefficient is offset by the factor \(m_k^{1/2-1/q_k}=2^k\) in the norm. Theorem~\ref{thm:mo-band}~\textnormal{(\ref{itm:mo-band-compact})} detects this obstruction because the multiplier norm tests all vectors in the unit ball. Corollary~\ref{cor:modular-compactness} shows that one may use finitely supported vectors, with no prescribed upper bound on the sizes of their supports. Indeed, for vectors of norm at most one supported on at most \(m\) coordinates beyond \(N\), the triangle inequality gives \(\|Tx\|_\Phi\le m\sup_{n>N}|b_n|\), which tends to zero for each fixed \(m\).

\section{Illustrative examples}\label{sec:examples}

\subsection{Supremum targets and weak convergence}

\begin{example}\label{ex:three-diagonals}
Let \(\omega_n=2^{n^2}\), \(\varphi(t)=e^{t^2}-1\), \(\Phi=\Phi^\omega\), and \(v_n=2^{n^2/2}n^\xi\) with \(\xi\in\mathbb R\). Since \(u\le e^u-1\le(e-1)u\) for \(0\le u\le1\), we have \(\varphi(2t)\le4(e-1)\varphi(t)\) for \(|t|\le\frac12\), so \(\Phi\in\delta_2\) because \(\omega_n\ge1\) and \(\omega_n\varphi(t)\le\varphi(1/2)\) implies \(|t|\le1/2\). By Theorem~\ref{thm:supremum}~\textnormal{(A)}, each diagonal of \(T:\ell_\infty(v)\to\ell_\varphi(\omega)\) is bounded exactly when its scaled sequence lies in \(\ell_\varphi(\omega)\), and boundedness implies compactness. Here \(u_n\asymp z_n\) means that each sequence is bounded above by a positive constant multiple of the other for all sufficiently large \(n\). For any fixed \(\lambda>0\) the same inequalities give the following three cases.
\begin{itemize}
\item For \(M_a\) with \(a\equiv1\), \(\omega_n\varphi(\lambda/v_n)\asymp\lambda^2n^{-2\xi}\) once \(\lambda\le v_n\). Hence \(M_a\) is compact if \(\xi>\frac12\) and unbounded otherwise.
\item For \(M_cL\) with \(c\equiv1\), \(\omega_n\varphi(\lambda/v_{n+1})\asymp\lambda^22^{-2n-1}(n+1)^{-2\xi}\) once \(\lambda\le v_{n+1}\). Hence \(M_cL\) is compact for every \(\xi\).
\item For \(RM_b\) with \(b\equiv1\), \(\omega_n\varphi(\lambda/v_{n-1})\ge\lambda^22^{2n-1}(n-1)^{-2\xi}\to\infty\) for \(n\ge2\). Hence \(RM_b\) is unbounded for every \(\xi\).
\end{itemize}
In particular, the tridiagonal matrix \(R+L\) never maps \(\ell_\infty(v)\) into \(\ell_\varphi(\omega)\), although its superdiagonal part \(L\) is compact for every \(\xi\).
\end{example}

\begin{example}\label{rem:half}
The coordinate inclusions of \(\ell_1\) into \(c_0\) and \(\ell_\infty\) have row norms one and essential norms \(1\) and \(1/2\), respectively~\cite{AxlerJewellShields1980}. The rank-one correction for the latter is \(Kx=\tfrac12(\sum_nx_n)\mathbf1\), where \(\mathbf1=(1,1,\ldots)\). 
\end{example}

\subsection{Limits for varying coordinate generators}\label{app:scope}

These examples concern the general criterion in Theorem~\ref{thm:mo-band} and the Musielak--Orlicz formulation of Theorem~\ref{thm:supremum}.

\begin{example}\label{ex:no-delta2}
Set \(\varphi_n(t)=|t|^{n+1}\) and \(v_n=1\). Since \(\sum_{n\ge1}2^{-(n+1)}=1/2\), the variable-exponent embedding criterion of Lang and Nekvinda~\cite{LangNekvinda2025} gives \(\ell_\Phi=\ell_\infty\) with equivalent norms. In fact \(\|x\|_\infty\le\|x\|_\Phi\le2\|x\|_\infty\). Since \(\widetilde\Phi(\mathbf1)=\infty\), the constant sequence lies outside \(h_\Phi\). By Proposition~\ref{thm:heart}, \(\Phi\notin\delta_2\), and by Theorem~\ref{thm:supremum}~\textnormal{(A)} the identity from \(\ell_\infty\) to \(\ell_\Phi\) is bounded and noncompact. Here \(\delta_n=1\), so \(\mathbf1\) also rules out an embedding into \(c_0(\delta)\).
\end{example}

\begin{example}\label{ex:destroy}
Let \(r_n=2^{-n}\) and \(d_n=2^n/n^2\), so that \(d_nr_n=n^{-2}\), and put \(\vartheta_n(t)=t^2+d_n(|t|-r_n)_+\) and \(\omega_n=n^2\), where \(u_+=\max\{u,0\}\).

The Musielak--Orlicz function \((\vartheta_n)_n\) belongs to \(\delta_2\) with \(K=8\), any \(\eta\), and \(\varepsilon_n=\frac43n^{-2}\). Indeed, for \(0\le t\le r_n/2\) we have \(\vartheta_n(2t)=4\vartheta_n(t)\). For \(t\ge7r_n/6\), the difference \(8\vartheta_n(t)-\vartheta_n(2t)=4t^2+d_n(6t-7r_n)\) is nonnegative. In the remaining range \(r_n/2<t<7r_n/6\), we have \(\vartheta_n(2t)-8\vartheta_n(t)\le d_n(2t-r_n)\le\tfrac43d_nr_n\).

The weighted Musielak--Orlicz function \((\omega_n\vartheta_n)_n\) does not belong to \(\delta_2\). For all sufficiently large \(n\), we have \(\omega_n\vartheta_n(r_n)=n^24^{-n}\le\eta\). Yet \(\omega_n[\vartheta_n(2r_n)-K\vartheta_n(r_n)]=1+(4-K)n^24^{-n}\to1\). Taking \(x_n=2^{-n}\) gives \(\sum_n\omega_n\vartheta_n(x_n)=\sum_nn^24^{-n}<\infty\), whereas \(\sum_n\omega_n\vartheta_n(2x_n)=\sum_n(4n^24^{-n}+1)=\infty\). Thus \(x\) lies in the space but not in its heart, \(c_{00}\) is not dense, and the conclusion of Proposition~\ref{thm:heart}~\textnormal{(ii)} fails, although \(\sum_n\vartheta_n(2x_n)<\infty\) without weights. For a single generator doubling near zero and weights bounded below by \(w>0\), the implication \(\omega_n\varphi(t)\le w\varphi(t_0)\Rightarrow |t|\le t_0\) precludes this phenomenon.
\end{example}

\begin{example}\label{ex:target-hypothesis}
Let \(\psi_n(t)=|t|^{n+1}\). Each \(x\in B_{\ell_1}\) satisfies \(\sum_n|x_n|^{n+1}\le\sum_n|x_n|\le1\), so the inclusion \(J:\ell_1\to\ell_\Psi\) is bounded. Testing on \(e_{N+1}\) gives \(\|J\|=\|Q_NJ\|=1\) for all \(N\ge0\). To compute the exact essential norm, apply the correction of Example~\ref{rem:half} only to the tail. Set \(w^{(N)}=Q_N\mathbf1\) and \(K_Nx=P_Nx+\tfrac12(\sum_{n>N}x_n)w^{(N)}\). For \(\lambda>1\), summing the geometric series gives \(\widetilde\Psi(w^{(N)}/\lambda)=\sum_{n>N}\lambda^{-(n+1)}=\lambda^{-(N+1)}/(\lambda-1)\). Hence \(w^{(N)}\in\ell_\Psi\) and \(K_N\) is bounded and of finite rank. The first \(N\) columns of \(J-K_N\) vanish, and \(|(J-K_N)e_k|=w^{(N)}/2\) for \(k>N\). The column formula \(\|S\|=\sup_k\|Se_k\|\) for bounded operators on \(\ell_1\) with values in a Banach space gives \(\|J-K_N\|=\tfrac12\|w^{(N)}\|_\Psi\). For \(N=0\) this gives \((1+\sqrt5)/4\), since \(\|\mathbf1\|_\Psi\) solves \(\lambda(\lambda-1)=1\). For general \(N\), the coordinate bound yields \(\|w^{(N)}\|_\Psi\ge1\), while the modular above tends to zero for every fixed \(\lambda>1\). Therefore \(\|w^{(N)}\|_\Psi\to1\). Together with Proposition~\ref{prop:comparison-tails}, this gives \(\essnorm{J}=\tfrac12<1=L(J)\), attaining the lower constant in Proposition~\ref{prop:comparison-tails}. The inclusion is noncompact, and the exact formula in Theorem~\ref{thm:mo-band}~\textnormal{(iii)} fails here even though the domain satisfies \(\delta_2\).

\end{example}

\begin{counterexample}\label{cex:not-weakly-null}
For \(p_n=1+1/n\), the normalized generators \(\varphi_n(t)=|t|^{p_n}\) satisfy global doubling with constant four. Since \((1-1/p_n)^{-1}=n+1\) and \(\sum_n2^{-(n+1)}<\infty\), the norm-equivalence criterion in~\cite{LangNekvinda2025} gives \(\ell_\Phi=\ell_1\) with equivalent norms. Thus \(f(x)=\sum_nx_n\) is continuous and \(f(\widehat e_n)=1\), so the normalized coordinates are not weakly null.

The same obstruction occurs with a single globally doubling \(N\)-function and a weight as in Corollary~\ref{cor:ratio}. This tests the weak convergence asserted in~\cite{Ramos2025}. Let \(\varphi(t)=|t|\log(1+|t|)\), \(s_n=2^{n/2}\) and \(\omega_n=1/\varphi(s_n)\). On the positive half-line \(\varphi''(t)=(t+2)/(1+t)^2>0\), and the two limits for an \(N\)-function follow from \(\varphi(t)/t=\log(1+t)\). Concavity of the logarithm gives \(\varphi(at)\le a^2\varphi(t)\) for \(a\ge1\). Thus \(\varphi\) satisfies global \(\Delta_2\) and \(1\le\omega_n/\omega_{n+1}\le2\).

For \(x\in B_{\ell_\varphi(\omega)}\), put \(y_n=|x_n|/s_n\). If \(y_n\ge s_n^{-1/2}\), then \(1+s_ny_n\ge1+\sqrt{s_n}\ge\sqrt{1+s_n}\). Hence \(\omega_n\varphi(x_n)=y_n\log(1+s_ny_n)/\log(1+s_n)\ge y_n/2\). On the remaining indices \(y_n<2^{-n/4}\). Hence \(\sum_ny_n\le2+\sum_n2^{-n/4}\), so \(g(x)=\sum_nx_n/s_n\) is continuous on \(\ell_\varphi(\omega)\). But \(\widehat e_n=s_ne_n\) and \(g(\widehat e_n)=1\) for every \(n\). Global doubling of \(\varphi\) alone therefore does not imply the weak convergence asserted in~\cite{Ramos2025}. The proof of Corollary~\ref{cor:ratio} is independent of this convergence.
\end{counterexample}

\begin{remark}\label{rem:weak-no-delta2}
In Example~\ref{ex:no-delta2}, the coordinates \(\widehat e_n=e_n\) are weakly null despite the failure of \(\delta_2\). Indeed, each \(f\in(\ell_\Phi)^*\) restricts to a continuous functional on \(c_0\) by equivalence of the norms, so \((f(e_n))_n\in\ell_1\). The equality case of Theorem~\ref{thm:supremum}~\textnormal{(B)} therefore applies.
\end{remark}

\begin{example}\label{ex:alternating-shift}
On \(X_{2,4}\) the generators \(t^2\) and \(t^4\) satisfy uniform global doubling with constant \(16\), and their complementary functions are uniformly doubling as well. Nevertheless, both shifts carry even input coordinates with the \(\ell_4\) norm to odd output coordinates with the \(\ell_2\) norm. For the unit vectors \(x^{(m)}=m^{-1/4}\sum_{k=1}^me_{2k}\), this gives \(\|Lx^{(m)}\|_\Phi=\|Rx^{(m)}\|_\Phi=m^{1/4}\). Thus both shifts are unbounded despite their bounded coefficients and normalized coordinates, as predicted by Corollary~\ref{thm:alternating-tridiagonal}.
\end{example}

\begin{example}\label{ex:power-decaying-shift}
On \(X_{p,q}\), \(1\le p<q<\infty\), take \(a=b=0\), \(c_{2k-1}=k^{-\alpha}\) and \(c_{2k}=k^{-\beta}\), where \(\alpha>0\) and \(\beta\ge0\). By the series test, \(c^{\mathrm o}\in\ell_{r_{p,q}}\) exactly when \(\alpha>1/r_{p,q}=1/p-1/q\). Corollary~\ref{thm:alternating-tridiagonal} therefore gives boundedness exactly under this condition and compactness exactly when it holds and \(\beta>0\). In the bounded case with \(\beta=0\), the two essential-norm estimates coincide and give \(\essnorm{T}=1\). At \(\alpha=1/r_{p,q}\) and \(\beta>0\), all coefficients tend to zero although \(T\) is unbounded. Indeed, put \(H_m=\sum_{k=1}^m1/k\). The unit vectors \(x^{(m)}=H_m^{-1/q}\sum_{k=1}^m k^{-1/q}e_{2k}\) satisfy \(\|Tx^{(m)}\|_{p,q}=H_m^{1/p-1/q}\to\infty\). For \(p=2\) and \(q=4\), the critical exponent is \(1/4\).
\end{example}

\subsection{Vanishing coefficients without compactness}

For a fixed pair \(1\le p<q<\infty\), Corollary~\ref{thm:alternating-tridiagonal}~\textnormal{(ii)} shows that a bounded tridiagonal operator on \(X_{p,q}\) with coefficients in \(c_0\) is compact. The following counterexample shows that this fails when the exponents on the even coordinates vary, even though they stay in a fixed compact interval. Hence, even for operators known to be bounded, the essential norm is not determined by the upper limits of the coefficients.

\begin{counterexample}\label{cex:noncompact}
Partition \(\N\) into consecutive blocks \(G_k\) of size \(m_k=2^{k^2}\), \(k\ge4\), and put \(q_k=2k/(k-2)\in(2,4]\). For \(j\in G_k\), define \(\varphi_{2j-1}(t)=t^2\) and \(\varphi_{2j}(t)=|t|^{q_k}\). Let \(T=RM_b\) with \(b_{2j}=2^{-k}\) for \(j\in G_k\), \(b_{2j-1}=0\), and \(a=c=0\). Here \(\delta_n=1\), and all exponents lie in \([2,4]\), so the generators satisfy uniform global doubling with constant \(16\). The conjugate exponents lie in \([4/3,2]\), so the complementary family also satisfies uniform global doubling. Since each block is finite, \(b_n\to0\).

After restricting to the even inputs and their corresponding odd outputs, the multiplier acts from the variable-exponent (Nakano) space with exponent \(q_k\) on \(G_k\) to \(\ell_2\). For background on Nakano multipliers see~\cite{KiwerskiTomaszewski}. We work directly with the Luxemburg norm to obtain the exact essential norm.

The image is supported on odd coordinates, where the norm is the \(\ell_2\) norm. Fix \(\lambda>1\). For \(j\in G_k\) the exponents \(q_k/2\) and \(k/2\) are conjugate. Young's inequality yields
\[
\left(\frac{b_{2j}}{\lambda}\right)^2|x_{2j}|^2
\le\frac{2}{q_k}|x_{2j}|^{q_k}
+\frac{2}{k}\left(\frac{b_{2j}}{\lambda}\right)^k
\le |x_{2j}|^{q_k}+\left(\frac{2^{-k}}{\lambda}\right)^k.
\]

\noindent\hspace*{\bodyparindent}For \(K\ge4\), set \(N_K=2\min G_K\). The nonzero outputs have indices \(2j+1\), so \(Q_{N_K}\) retains precisely the contributions from blocks \(k\ge K\). Summing over these blocks for \(x\in B_{\ell_\Phi}\) gives
\begin{equation}\label{eq:block-tail}
\frac{\|Q_{N_K}Tx\|_\Phi^2}{\lambda^2}
\le 1+\sum_{k\ge K}m_k(2^{-k}/\lambda)^k
=1+\sum_{k\ge K}\lambda^{-k}.
\end{equation}

\noindent\hspace*{\bodyparindent}Since \(Q_{N_4}T=T\), taking \(\lambda=2\) and \(K=4\) gives \(\|T\|\le3/\sqrt2\). For each fixed \(\lambda>1\), taking the supremum over the unit ball and letting \(K\to\infty\) in~\eqref{eq:block-tail} gives \(\lim_N\|Q_NT\|\le\lambda\). Letting \(\lambda\downarrow1\) yields an upper bound of one.

For the reverse estimate, let \(u^{(k)}\) equal \(m_k^{-1/q_k}\) on the even coordinates \(2j\) with \(j\in G_k\), and vanish elsewhere. Then \(\|u^{(k)}\|_\Phi=1\) and \(\|Tu^{(k)}\|_\Phi=2^{-k}m_k^{1/2-1/q_k}=2^{-k}m_k^{1/k}=1\). The images have disjoint odd supports, so \(\|Tu^{(k)}-Tu^{(l)}\|_\Phi=\sqrt2\) for \(k\ne l\). Moreover, for each \(N\) a sufficiently late block gives \(Q_NTu^{(k)}=Tu^{(k)}\), hence \(\|Q_NT\|\ge1\). Since \(\Phi\in\delta_2\), Theorem~\ref{thm:mo-band}~\textnormal{(iii)} gives \(\essnorm{T}^{\ell_\Phi\to\ell_\Phi}=\mu_{-1}=\lim_{N\to\infty}\|Q_NT\|=1\).

The same matrix is compact from \(\ell_\Phi\) into \(\ell_\infty\) and on \(\ell_\infty\). Its row norms for both mappings tend to zero with \(b_n\) by Theorem~\ref{thm:supremum}~\textnormal{(B)} and Corollary~\ref{thm:infty}. Thus the comparison in~\cite{Ramos2025} for a fixed Orlicz function does not extend to arbitrary coordinate generators, even with uniform doubling of both families and boundedness of the self-map. Here \(\|T\widehat e_n\|_\Phi=|b_n|\to0\), although the normalized blocks retain their norm.
\end{counterexample}

\section{Conclusions}\label{sec:conclusions}

For finite-band matrices between Musielak--Orlicz sequence spaces, compactness is equivalent to approximation of every reindexed multiplier by finitely supported multipliers. No doubling assumption is needed. The limit of the output tail norms lies between the essential norm and twice that norm. It equals the essential norm for a reflexive domain or a target satisfying \(\delta_2\). Example~\ref{ex:target-hypothesis} attains the other endpoint.

For a finite-band matrix from a weighted supremum space to \(\ell_\Phi\), the scaled diagonals must lie in the heart \(h_\Phi\) for compactness, and this condition suffices. In the reverse direction, compactness is equivalent to the vanishing of the row norms. The essential norm can depend on whether the target is \(c_0(v)\) or \(\ell_\infty(v)\).

The distinction between testing coordinates and testing blocks persists under uniform doubling. The weighted shift in Counterexample~\ref{cex:noncompact} has essential norm one, although \(\|T\widehat e_n\|_\Phi\to0\). The multiplier tails detect the normalized block vectors whose images have norm one and disjoint supports.


\begin{thebibliography}{99}
\setlength{\itemsep}{2pt plus 1pt}
\small
\raggedright

\bibitem{AlAlamEtAl2018}
I.~Al Alam, L.~Gaillard, G.~Habib, P.~Lef\'evre, and F.~Maalouf,
  \textit{Essential norm of {Ces\`aro} operators on \(L^p\)
  and {Ces\`aro} spaces}, Journal of Mathematical Analysis and Applications
  \textbf{467} (2018), no.~2, 1038--1065.
  \url{https://doi.org/10.1016/j.jmaa.2018.07.038}.

\bibitem{AxlerJewellShields1980}
S.~Axler, N.~Jewell, and A.~Shields, \textit{The essential norm of an operator and its adjoint}, Transactions of the American Mathematical Society \textbf{261} (1980), no.~1, 159--167.
  \url{https://doi.org/10.1090/S0002-9947-1980-0576869-9}.

\bibitem{Brezis2011}
H.~Brezis, \textit{Functional Analysis, Sobolev Spaces and Partial Differential
  Equations}, Universitext, Springer, New York, 2011.
  \url{https://doi.org/10.1007/978-0-387-70914-7}.

\bibitem{Caicedo2023}
A.~Caicedo, J.~C. Ramos-Fern{\'a}ndez, and M.~Salas-Brown, \textit{On the
  compactness and the essential norm of operators defined by infinite
  tridiagonal matrices}, Concrete Operators \textbf{10} (2023), no.~1,
  Article~20220143. \url{https://doi.org/10.1515/conop-2022-0143}.

\bibitem{Cardona2025}
J.~D. Cardona-Gutierrez, J.~C. Ramos-Fern{\'a}ndez, and H.~Vacca-Gonz{\'a}lez,
  \textit{Compactness of the difference of weighted composition operators
  between weighted \(\ell^p\) spaces}, CUBO, A Mathematical Journal \textbf{27}
  (2025), no.~1, 119--133. \url{https://doi.org/10.56754/0719-0646.2701.119}.

\bibitem{Carpintero2022}
C.~Carpintero, J.~C. Ramos-Fern{\'a}ndez, and J.~E. Sanabria, \textit{Weighted
  composition operators between two different weighted sequence spaces},
  Advances in Pure and Applied Mathematics \textbf{13} (2022), no.~2, 29--42.
  \url{https://doi.org/10.21494/ISTE.OP.2022.0811}.

\bibitem{Castillo2025}
R.~E. Castillo, H.~C. Chaparro, and O.~A. Chaparro, \textit{Multiplication
  operator on weighted {Lebesgue} sequence spaces}, Gulf Journal of Mathematics
  \textbf{19} (2025), no.~2, 77--92.
  \url{https://doi.org/10.56947/gjom.v19i2.2692}.

\bibitem{ChandlerWildeChonchaiyaLindner2023}
S.~N. Chandler-Wilde, R.~Chonchaiya, and M.~Lindner, \textit{Convergent
  spectral inclusion sets for banded matrices}, Proceedings in Applied
  Mathematics and Mechanics \textbf{23} (2023), Article~e202300016.
  \url{https://doi.org/10.1002/pamm.202300016}.

\bibitem{Delpech2009}
S.~Delpech, \textit{A short proof of {Pitt}'s compactness theorem}, Proceedings
  of the American Mathematical Society \textbf{137} (2009), no.~4, 1371--1372.
  \url{https://doi.org/10.1090/S0002-9939-08-09617-2}.

\bibitem{DjakovRamanujan2000}
P.~B. Djakov and M.~S. Ramanujan, \textit{Multipliers between {Orlicz} sequence
  spaces}, Turkish Journal of Mathematics \textbf{24} (2000), no.~3, 313--319.
  \url{https://journals.tubitak.gov.tr/math/vol24/iss3/11/}.

\bibitem{ElShabrawy2022}
S.~R. El-Shabrawy, \textit{Compactness criteria and spectra of some infinite
  lower triangular matrices}, Filomat \textbf{36} (2022), no.~17, 5913--5933.
  \url{https://doi.org/10.2298/FIL2217913E}.

\bibitem{Hagger2016}
R.~Hagger, M.~Lindner, and M.~Seidel, \textit{Essential pseudospectra and essential norms of band-dominated operators}, Journal of Mathematical Analysis and Applications \textbf{437} (2016), no.~1, 255--291.
  \url{https://doi.org/10.1016/j.jmaa.2015.11.060}.
  Preprint available at \url{https://arxiv.org/abs/1504.00540}.

\bibitem{HarjulehtoHasto2019}
P.~Harjulehto and P.~H{\"a}st{\"o}, \textit{Orlicz Spaces and Generalized Orlicz Spaces}, Lecture Notes in Mathematics, vol.~2236, Springer, Cham, 2019. \url{https://doi.org/10.1007/978-3-030-15100-3}.

\bibitem{HudzikYe1990}
H.~Hudzik and Y.~Ye, \textit{Support functionals and smoothness in
  {Musielak--Orlicz} sequence spaces endowed with the {Luxemburg} norm},
  Commentationes Mathematicae Universitatis Carolinae \textbf{31} (1990),
  no.~4, 661--684. \url{https://dml.cz/handle/10338.dmlcz/106902}.

\bibitem{KiwerskiTomaszewski}
T.~Kiwerski and J.~Tomaszewski, \textit{Essential norms of pointwise
  multipliers in the non-algebraic setting}, Mathematische Nachrichten
  \textbf{299} (2026), no.~8, 1917--1955.
  \url{https://doi.org/10.1002/mana.70174}, preprint, version~5 (2024).
  \url{https://arxiv.org/abs/2212.06723v5}.

\bibitem{KolwiczPanfil2012}
P.~Kolwicz and A.~Panfil, \textit{Local \(\Delta_2^E\) condition in generalized Calder\'on--Lozanovski\u{\i} spaces}, Taiwanese Journal of Mathematics \textbf{16} (2012), no.~1, 259--282.
  \url{https://doi.org/10.11650/twjm/1500406540}.

\bibitem{LangNekvinda2025}
J.~Lang and A.~Nekvinda, \textit{Embeddings between sequence variable Lebesgue spaces, strict and finitely strict singularity}, Mathematische Nachrichten \textbf{298} (2025), no.~9, 2926--2941.
  \url{https://doi.org/10.1002/mana.12031}.

\bibitem{LesnikTomaszewski2021}
K.~Le{\'s}nik and J.~Tomaszewski, \textit{Pointwise multipliers of
  {Musielak--Orlicz} spaces and factorization}, Revista Matem\'atica
  Complutense \textbf{34} (2021), 489--509.
  \url{https://doi.org/10.1007/s13163-020-00360-0}.

\bibitem{LindenstraussTzafriri1977}
J.~Lindenstrauss and L.~Tzafriri, \textit{Classical Banach Spaces I: Sequence
  Spaces}, \textit{Ergebnisse der Mathematik und ihrer Grenzgebiete}, vol.~92,
  Springer-Verlag, Berlin--Heidelberg--New York, 1977.

\bibitem{Musielak1983}
J.~Musielak, \textit{Orlicz Spaces and Modular Spaces}, \textit{Lecture Notes
  in Mathematics}, vol. 1034, Springer-Verlag, Berlin--Heidelberg, 1983.
  \url{https://doi.org/10.1007/BFb0072210}.

\bibitem{Patra2019}
A.~Patra, R.~Birbonshi, and P.~D. Srivastava, \textit{On some study of the fine spectra of triangular band matrices}, Complex Analysis and Operator Theory \textbf{13} (2019), no.~3, 615--635.
  \url{https://doi.org/10.1007/s11785-017-0739-4}.

\bibitem{Quevedo2026}
H.~L. Quevedo-Enciso, J.~C. Ramos-Fern{\'a}ndez, and M.~Salas-Brown,
  \textit{Compactness of pointwise continuous operators in general {K\"othe}
  sequence spaces}, Gulf Journal of Mathematics \textbf{22} (2026), no.~1,
  1--11. \url{https://doi.org/10.56947/gjom.v22i1.3941}.

\bibitem{Ramos2025}
J.~C. Ramos-Fern{\'a}ndez, C.~J. Ramos-Salas, and M.~Salas-Brown,
  \textit{Continuity and essential norm of operators defined by infinite
  tridiagonal matrices in weighted {Orlicz} and \(\ell^\infty\) spaces}, Open
  Mathematics \textbf{23} (2025), Article~20250160.
  \url{https://doi.org/10.1515/math-2025-0160}.

\bibitem{Rivera2024}
J.~C. Ramos-Fern{\'a}ndez, M.~A. Rivera-Sarmiento, and M.~Salas-Brown,
  \textit{The essential norm of bounded diagonal infinite matrices acting on
  {Banach} sequence spaces}, Demonstratio Mathematica \textbf{57} (2024),
  no.~1, Article~20230263. \url{https://doi.org/10.1515/dema-2023-0263}.

\bibitem{RamosSalas2017}
J.~C. Ramos-Fern{\'a}ndez and M.~Salas-Brown, \textit{On multiplication operators acting on K\"othe sequence spaces}, Afrika Matematika \textbf{28} (2017), nos.~3--4, 661--667.
  \url{https://doi.org/10.1007/s13370-016-0475-3}.
\bibitem{RamosSalas2020}
J.~C. Ramos-Fern{\'a}ndez and M.~Salas-Brown, \textit{The essential norm of
  multiplication operators acting on {Orlicz} sequence spaces}, Proyecciones
  \textbf{39} (2020), no.~6, 1407--1414.
  \url{https://doi.org/10.22199/issn.0717-6279-2020-06-0086}.

\bibitem{Schep2023}
A.~R. Schep, \textit{The essential spectrum, norm, and spectral radius of
  abstract multiplication operators}, Concrete Operators \textbf{10} (2023),
  no.~1, Article~20220141. \url{https://doi.org/10.1515/conop-2022-0141}.

\bibitem{Seidel2022}
M.~Seidel, \textit{A note on generalized invertibility and invariants of
  infinite matrices}, Aequationes Mathematicae \textbf{96} (2022), 639--652.
  \url{https://doi.org/10.1007/s00010-021-00810-0}.

\bibitem{Stevic2017}
S.~Stevi{\'c}, \textit{Essential norm of some extensions of the generalized
  composition operators between \(k\)th weighted-type spaces}, Journal of
  Inequalities and Applications \textbf{2017} (2017), Article~220.
  \url{https://doi.org/10.1186/s13660-017-1493-x}.

\bibitem{Voigt2022}
J.~Voigt, \textit{The essential norm of multiplication operators on
  \(L_p(\mu)\)}, Afrika Matematika \textbf{33} (2022), Article~47.
  \url{https://doi.org/10.1007/s13370-022-00985-y}.

\bibitem{Zlatanov2013}
B.~Zlatanov, \textit{Some expressions for the {Riesz} angle of weighted
  {Orlicz} sequence spaces}, Mathematical Sciences \textbf{7} (2013),
  Article~13. \url{https://doi.org/10.1186/2251-7456-7-13}.

\end{thebibliography}
\end{document}